\documentclass[11pt,a4paper]{article}
\usepackage[T1]{fontenc}
\ifdefined\pdfglyphtounicode
  \InputIfFileExists{glyphtounicode-cmex.tex}{}{}
\fi
\usepackage[utf8]{inputenc}
\usepackage[american]{babel}
\usepackage{lmodern,microtype,mathtools,amssymb,amsthm,geometry,enumitem}
\usepackage{needspace}
\usepackage{tikz}
\usetikzlibrary{arrows.meta}
\definecolor{ink}{RGB}{24,61,88}
\definecolor{sea}{RGB}{24,102,106}
\definecolor{tone}{RGB}{155,66,22}
\usepackage{hyperref}
\hypersetup{hidelinks,pdftitle={Busemann products and their boundary decompositions},pdfauthor={Thomas Foertsch}}
\setlist[enumerate]{label=\textup{(\roman*)},leftmargin=2.2em,itemsep=1pt}
\numberwithin{equation}{section}
\newtheorem{theorem}{Theorem}[section]
\newtheorem{proposition}[theorem]{Proposition}
\newtheorem{lemma}[theorem]{Lemma}
\newtheorem{corollary}[theorem]{Corollary}
\newtheorem{conjecture}[theorem]{Conjecture}
\theoremstyle{definition}
\newtheorem{definition}[theorem]{Definition}
\newtheorem{example}[theorem]{Example}
\theoremstyle{remark}
\newtheorem{remark}[theorem]{Remark}
\newcommand{\CAT}{\operatorname{CAT}}
\newcommand{\HH}{\mathcal H}
\newcommand{\R}{\mathbb R}
\newcommand{\bd}{\partial_\infty}
\newcommand{\dd}{\mathrm d}
\newcommand{\bx}{\boxtimes}
\newcommand{\lp}{\mathbin{\times_2}}
\newcommand{\Tip}{\operatorname{Tip}}
\newcommand{\diam}{\operatorname{diam}}
\newcommand{\id}{\operatorname{id}}
\newcommand{\arank}{\operatorname{rank}_{\mathrm{aff}}}
\newcommand{\Pgeo}{\mathcal P_{\mathrm{geo}}}
\newcommand{\HM}{Hamenst\"adt}
\newcommand{\cG}{\mathcal G}
\newcommand{\Hyp}{\mathbb H}
\newcommand{\iso}{\cong}
\title{Busemann products and their boundary decompositions}
\author{Thomas Foertsch}
\date{\small December 28, 2026}
\begin{document}
\maketitle
\begin{abstract}
The Busemann product pairs points of equal Busemann height and counts
motion in the common height direction once. For complete $\CAT(-1)$
factors we prove that the intrinsic and finite-chain metrics agree
and give a complete geodesic space. For two factors we prove the
$\CAT(-1)$ bound directly if one is a real tree or an exponential
extension of a complete $\CAT(0)$ space with its standard marking.

If the nonempty punctured boundary of a complete $\CAT(-1)$ space
admits approximate midpoints in the exact \HM{} metric, it is complete
$\CAT(0)$ and its exponential extension recovers the union of all
geodesic lines. For exponential extensions, finite marked Busemann
factorizations correspond to finite metric product decompositions
of this boundary. We obtain canonical decompositions when the boundary has finite affine
rank or the space is proper. Without the length hypothesis,
even a proper tree can have inequivalent decompositions. Finally, the poles preserving the length property
of the exact metric are determined by cone vertices. In the visual
topology they form either a singleton or a sphere in a Hilbert space.
\end{abstract}

\HM{} metric, metric decomposition, warped product, spherical join.

\section{Introduction}\label{sec:intro}
The Euclidean product and the spherical join combine spaces with a
common upper curvature bound of $0$ and $1$, respectively. For the
join we take angular metrics of diameter at most $\pi$. The Euclidean
cone relates the two operations by
\[
 C_0(A*B)\iso C_0(A)\lp C_0(B).
\]
For positive integers $p,q$ this gives the familiar correspondence
between $S^{p-1}*S^{q-1}\iso S^{p+q-1}$ and
$\R^p\lp\R^q\iso\R^{p+q}$.
What operation plays the same role in negative curvature? The
ordinary product of two nontrivial geodesic spaces contains a flat
rectangle. In real hyperbolic space, however, choosing a point at
infinity singles out a height coordinate. Sharing this coordinate
and combining the horospherical directions gives
\begin{equation}\label{eq:hyper-dimension}
 \Hyp^{p+1}\bx\Hyp^{q+1}\iso\Hyp^{p+q+1}.
\end{equation}
The marked hyperbolic line is the unit. Our purpose is to define
this operation intrinsically and to determine when its factors
can be recovered from the boundary.

Let $X,Y$ be complete $\CAT(-1)$ spaces with chosen Busemann functions
$b_X,b_Y$, decreasing at unit speed toward the marked ends. On
\[
 S=\{(x,y)\in X\times Y:b_X(x)=b_Y(y)\}
 \quad\text{put}\quad h(x,y)=b_X(x).
\]
For an absolutely continuous curve $\gamma=(x,y)$ in $S$ set
\begin{equation}\label{eq:intro-action}
 L_*(\gamma)=\int\!\sqrt{|\dot x|^2+|\dot y|^2-|(h\circ\gamma)'|^2}\,\dd t .
\end{equation}
The \emph{Busemann product} $X\bx Y$ is $S$ with the distance $d_*$
obtained by infimizing this length. The markings include the additive
constants of the Busemann functions.

\paragraph{The choice of metric.}
Brady and Farb \cite[\S4]{BF98} used synchronized horospheres to
construct quasi-isometric embeddings into products of real hyperbolic
spaces. Related bilipschitz embeddings were obtained for warped
products in \cite{F02} and for products of Hadamard manifolds of
pinched negative curvature in \cite[Theorem~1]{FS05rank}.
For proper geodesic Gromov hyperbolic spaces, Foertsch and Schroeder
\cite[Theorems~1 and~2]{FS03} studied pairs at equal distances from
basepoints or at equal Busemann levels, with the length metric induced
by the Euclidean product. They also considered the intrinsic metric induced by the maximum metric
\cite[Remark~1(iii)]{FS03}. In subsequent work they used the restricted maximum
metric, allowing a tolerance in the level condition \cite{FS05product}.

The \emph{horocyclic} (or \emph{horospherical}) product uses opposite
heights, \mbox{$b_X(x)+b_Y(y)=0$}. Examples include the Diestel--Leader
graphs $\mathrm{DL}(p,q)$ with $p,q\ge2$ and the geometry
$\mathrm{Sol}$. Neither is Gromov hyperbolic.%
\footnote{See T.~Ferragut, \emph{Geodesics and visual boundary of
horospherical products}, Ann. Fac. Sci. Toulouse Math. (6) \textbf{35}
(2026), no.~2, 351--406, \href{https://doi.org/10.5802/afst.1849}{doi:10.5802/afst.1849}.
For an admissible metric in the sense of that paper, Theorem~1.1
identifies distances at a fixed height with the sum of the factor
distances up to a bounded error. Taking two points far apart in
each horosphere gives four pairs for which the two largest sums in
Gromov's four-point condition differ by an arbitrarily large amount.}
In the Busemann product the heights agree, $b_X(x)=b_Y(y)$.
The simultaneous flow toward the marked ends decreases this common
height and contracts both horospherical directions.

Even on the same set $S$ the height correction in
\eqref{eq:intro-action} changes the curvature. For the real hyperbolic
factors in \eqref{eq:hyper-dimension} the induced Riemannian metric
and the Busemann product metric have squared line elements
\[
 2\,\dd h^2+e^{2h}(|\dd x|^2+|\dd y|^2)
 \quad\text{and}\quad
 \dd h^2+e^{2h}(|\dd x|^2+|\dd y|^2),
\]
where $x,y$ now denote horizontal coordinates. The second metric has
curvature $-1$. Pulling it back by $(h,x,y)\mapsto
(h,x/\sqrt2,y/\sqrt2)$ and multiplying by two gives the first,
of curvature $-1/2$.

\begin{conjecture}[Formulation of version 1]\label{conj:general}
The Busemann product of two complete $\CAT(-1)$ spaces marked by
Busemann functions is a complete $\CAT(-1)$ space.
\end{conjecture}
The general assertion is going to be proved in \cite[Theorem~1.1]{FCurv}.
The proof matches points on geodesics by supporting slopes of their
height functions. Varying
the matching independently in the two factors recovers the mixed
term of a hyperbolic Jacobi inequality. The arguments below are
independent of this curvature assertion.

\paragraph{Metric foundations and special cases.}
There is a second way of arriving at the metric in
\eqref{eq:intro-action}. Given $p,q\in S$, subtract the squared
height difference directly from the squared product distance and put
\[
 \rho(p,q)^2=d_X(p_X,q_X)^2+d_Y(p_Y,q_Y)^2-(h(p)-h(q))^2.
\]
The resulting cost can fail the triangle inequality. Nevertheless,
if we take the infimum of the total cost of finite chains from $p$
to $q$, we recover the intrinsic metric. We obtain the same answer
if we prescribe any positive upper bound on the cost of each step.
In the notation of Section~\ref{sec:metric} we prove
\[
 d_{\mathrm{ch}}=d_\varepsilon=d_0=d_*,
 \qquad d_\infty\le d_*\le\rho\le d_2\le\sqrt2\,d_\infty .
\]
Here $d_\infty$ and $d_2$ are the maximum and Euclidean product
distances restricted to $S$. The inequalities imply completeness.

For any finite number of factors we identify the integrand with
metric speed and show that the common height is a Busemann function.
The marked metric is independent of the grouping of the factors. To obtain
geodesics without local compactness, we first extract a uniformly
convergent subsequence of the real-valued height functions of an
energy-minimizing sequence. An energy estimate for three comparison
paths then forces uniform convergence in the factors
(Proposition~\ref{prop:compact}). Proposition~\ref{prop:cat0}
specifies which conclusions also hold for complete $\CAT(0)$ factors.

One class of factors admits a particularly simple description. For
a complete $\CAT(0)$ space $Z$ let
\begin{equation}\label{eq:intro-H}
 \HH(Z)=\R\times_{e^h} Z
\end{equation}
with the standard height $h$. We call these exponential extensions
\emph{Alexander--Bishop spaces}, or \emph{A/B spaces}, after the
warped product theory of \cite{AB98,AB04,AB16}.
For any marked complete $\CAT(-1)$ space $Y$ we prove directly that
$\HH(Z)\bx Y\iso Y\times_{e^{b_Y}}Z$ is $\CAT(-1)$. In particular,
\[
 \HH(Z)\bx\HH(W)\iso\HH(Z\lp W)
\]
for complete $\CAT(0)$ bases. This gives \eqref{eq:hyper-dimension}
(Corollary~\ref{cor:ABidentities}). We also prove the curvature
bound when one factor is a real tree, by gluing horoballs
(Proposition~\ref{prop:treefactor}).

\paragraph{Reconstruction and decomposition.}
Foertsch and Radke \cite{FR11} characterized exponential extensions
using strong visibility at the pole and geodesicity of the exact
\HM{} metric. In Theorem~\ref{thm:FR} we assume only that the
nonempty punctured boundary admits approximate midpoints in this
metric. We first recover the distances between points on any two
lines with one end at the pole. Evaluating the pole lines of the
approximate midpoints at a suitable common height forces convergence
to the interior midpoint. This yields an actual boundary midpoint
and the $\CAT(0)$ midpoint inequality
on the boundary. The reconstructed subspace is exactly the union
of all geodesic lines in $X$.

For the decomposition problem the converse to the product identity
above is essential. If a marked product is of A/B type, why should
its individual factors have this form? We embed each factor by
fixing pole lines in the others. The corresponding coordinate
retraction preserves height and induces a short retraction of the
base at height zero. Its image is a closed convex subset of the
base and determines the factor at every height.
This reduces the uniqueness problem to the metric de Rham theorems of
Foertsch and Lytchak \cite{FL08} and Lytchak \cite{L26}, extending
the classical decomposition of de Rham \cite{dR52}.

\Needspace{7\baselineskip}
\begin{theorem}[Marked Busemann decomposition]\label{thm:main}
Let $(X,\omega,b)$ be a Busemann-marked complete $\CAT(-1)$ space.
Suppose every point lies on a geodesic line and the exact \HM{}
metric on $Z=\bd X\setminus\{\omega\}$ is a length metric.
Then $Z$ is complete $\CAT(0)$ and $X$ is strongly visible at $\omega$.
Finite height-preserving Busemann factorizations of $X$ into complete
$\CAT(-1)$ spaces correspond to finite $\ell^2$ product decompositions of
$Z$. Every factor of $X$ in such a factorization is itself of A/B type.

If $Z$ has finite affine rank, its canonical decomposition
$Z\iso\R^n\lp Z_1\lp\cdots\lp Z_k$ into a Euclidean block and
nontrivial irreducible non-Euclidean factors lifts to
\begin{equation}\label{eq:decomp}
 X\iso\Hyp^{n+1}\bx\HH(Z_1)\bx\cdots\bx\HH(Z_k).
\end{equation}
The real-hyperbolic block is maximal and each $\HH(Z_i)$ is
marked-irreducible. The Euclidean fiber through each point of $Z$
is unique. A single permutation matches the non-Euclidean factor
fibers of any two such decompositions at every point, and likewise
their hyperbolic lifts.

If $X$ is proper, the same conclusions hold without a dimension bound,
allowing countably many non-Euclidean factors. The completed product is
defined via the pointed $\ell^2$ product of the bases.
\end{theorem}

Section~\ref{sec:proper} identifies the resulting exponential extension
with the completion of the union of the finite products obtained by
fixing the remaining base coordinates.

The two hypotheses on $X$ and its boundary play different roles.
If some points of $X$ lie on no line, a decomposition of the
boundary may lift only to the union of the lines
(Section~\ref{subsec:recognition}). If the length hypothesis fails,
even uniqueness can be lost. In Theorem~\ref{thm:treecounter} a proper,
geodesically complete tree has two marked decompositions into
irreducible factors of different isometry types. In this example
the exact boundary metric is a maximum product.

\paragraph{Changing the pole.}
Even in an A/B space a change of pole can destroy the length
property of the exact metric. This can happen when both poles
lie on the ideal boundary of the same real-hyperbolic factor slice
(Example~\ref{ex:half}). We characterize the permissible changes
by metric inversion.

\Needspace{7\baselineskip}
\begin{theorem}[Admissible changes of pole]\label{thm:intropole}
Let $X=\HH(Z)$ with $Z$ complete $\CAT(0)$ and standard pole $\omega$.
For $a\in Z$ the following are equivalent.
\begin{enumerate}
\item The exact \HM{} metric at $a$ is a length metric, or equivalently
is geodesic.
\item $Z$ is a metric cone with vertex $a$.
\item An isometry of $X$ sends $\omega$ to $a$.
\end{enumerate}
In this case, for each $o\in X$ there is an involutive isometry fixing
$o$ and interchanging $\omega$ and $a$. The exact \HM{} spaces at
admissible poles normalized at the same $o$ are isometric.
\end{theorem}

For any complete $\CAT(0)$ base, the admissible poles form either a
singleton or the visual boundary of a distinguished hyperbolic
subspace. In the latter case this boundary is a sphere in a Hilbert
space. Under either decomposition hypothesis of
Theorem~\ref{thm:main}, this sphere, when present, is $S^n$, where $n$ is the dimension of the Euclidean
block of $Z$ (Theorem~\ref{thm:locus}). Section~\ref{sec:conical}
relates this description to the spherical joins of Section~\ref{sec:joins}.

A companion manuscript \cite{FDP} studies the radial analog obtained
by synchronizing distances from chosen basepoints. For hyperbolic
cones it relates distance product decompositions to decompositions
of the link and classifies the admissible cone centers. Neither
companion manuscript is needed in the proofs below.

\Needspace{9\baselineskip}
\section{Spherical join decompositions}\label{sec:joins}
The cone construction converts spherical joins into Euclidean
products. To apply a metric decomposition theorem in the reverse
direction, we have to recognize the factors of a given product
splitting as cones and to recover their links at the original vertex.

We follow the conventions of \cite[Chapters~I.5 and II.3]{BH99}.
All links carry angular metrics of diameter at most $\pi$. If one
starts with a space of larger diameter, the cone construction uses
the metric truncated at $\pi$.

\begin{definition}[Cone and join]\label{def:cones}
The Euclidean cone $C_0(L)$ over a nonempty link $L$ is obtained from
$[0,\infty)\times L$ by collapsing $\{0\}\times L$ to the vertex. Its
distance satisfies
\begin{equation}\label{eq:cone}
 d_{C_0}((r,\xi),(s,\eta))^2=r^2+s^2-2rs\cos d_L(\xi,\eta).
\end{equation}
For nonempty $A,B$ the spherical join $A*B$ has coordinates
$(a,b,\theta)$, $0\le\theta\le\pi/2$, ignoring $b$ at $0$ and $a$
at $\pi/2$. The distance between $(a,b,\theta)$ and $(a',b',\theta')$
is determined in $[0,\pi]$ by
\begin{equation}\label{eq:join}
 \cos d=\cos\theta\cos\theta'\cos d_A(a,a')
       +\sin\theta\sin\theta'\cos d_B(b,b').
\end{equation}
The empty link is the join unit, with $C_0(\varnothing)$ a point.
The cone over a singleton is a ray. A nonempty link is
\emph{join-irreducible} if every join splitting has an empty factor.
\end{definition}

The formulas give a vertex-preserving isometry
\begin{equation}\label{eq:conejoin}
 C_0(A*B)\iso C_0(A)\lp C_0(B),\qquad
 (r,a,b,\theta)\longmapsto ((r\cos\theta,a),(r\sin\theta,b)).
\end{equation}
Indeed the sum of the two squared cone distances on the right has
mixed term $-2rs\cos d$, with $\cos d$ as in \eqref{eq:join}. Conversely
the two radii determine $r$ and, for $r>0$, the angle $\theta$.
A direction belonging to a zero radius is immaterial, exactly as
in the definition of the join.

For two unit points the cone distance is $2\sin(d_L/2)$. Thus the
unit sphere about a specified vertex, with its induced distance,
determines the angular metric of the link. This also shows that the
link of a complete cone is complete. For the converse, the radii of
a Cauchy sequence in the cone are Cauchy. If they tend to zero, the
sequence converges to the vertex. Otherwise the identity
\[
 d_{C_0}((r,\xi),(s,\eta))^2=(r-s)^2+4rs\sin^2\bigl(d_L(\xi,\eta)/2\bigr)
\]
shows that the directions are Cauchy, and completeness of the link
gives a limit in the cone.

The cone is $\CAT(0)$ exactly when its link is $\CAT(1)$
\cite[Theorem~II.3.14]{BH99}. We use the usual convention that geodesics
in a $\CAT(1)$ space are required for distances less than $\pi$,
so $S^0$ is included.

\begin{lemma}[Factors of cones]\label{lem:conefactors}
If a complete $\CAT(0)$ cone splits as a finite or countable pointed
$\ell^2$ product (Definition~\ref{def:completed}) with vertex $v=(v_i)$, every factor is a complete
$\CAT(0)$ cone at $v_i$.
\end{lemma}
\begin{proof}
We first record why a geodesic in the product has constant speed
in each coordinate, even for a countable product. Let $\gamma$ be
a constant-speed segment from $x$ to $y$ on $[0,1]$. For $0<t<1$ put
\[
 a_i=d_i(x_i,\gamma_i(t)),\quad
 b_i=d_i(\gamma_i(t),y_i),\quad c_i=d_i(x_i,y_i).
\]
The three vectors belong to $\ell^2$ and satisfy
\[
 0\le c\le a+b,\qquad
 \|c\|_2\le\|a+b\|_2\le\|a\|_2+\|b\|_2=\|c\|_2 .
\]
Equality in the first norm inequality gives $c_i=a_i+b_i$ for
every $i$. In the nonconstant case equality in the second makes
$a,b$ positively proportional. Since $\|a\|_2=t\|c\|_2$, we obtain
$a=tc$ and $b=(1-t)c$. The same conclusion holds for a constant
segment. Applying the argument to subsegments gives
$d_i(\gamma_i(s),\gamma_i(t))=|s-t|c_i$.

Identify a factor with the slice obtained by fixing all other
coordinates at those of $v$. This slice is closed, and the observation
just made shows that it is convex. In particular it is complete
$\CAT(0)$. If $x\ne v$ belongs to the slice, the radial segment
$[v,x]$ extends in the cone to a ray. Every other coordinate is
constant on $[v,x]$ and hence, by constant coordinate speed on every
longer segment, on the whole ray. Thus the slice consists precisely
of the vertex and the rays corresponding to its unit points.
These points determine a closed sublink, and restricting
\eqref{eq:cone} identifies its cone isometrically with the slice.
For a one-point slice the sublink is empty.
\end{proof}

Thus finite product splittings of $C_0(L)$ give join splittings of $L$
by taking unit directions at the common vertex, and conversely by
\eqref{eq:conejoin}. In particular, the link of the Euclidean block
$\R^n$ is $S^{n-1}$ when $n>0$.

\Needspace{7\baselineskip}
\begin{theorem}[Spherical decomposition]\label{thm:spherical}
Let $L$ be a complete angular $\CAT(1)$ space. If $C_0(L)$ has
finite affine rank, in particular if $L$ is finite-dimensional, then
\begin{equation}\label{eq:spherical}
 L\iso S^{n-1}*L_1*\cdots*L_k .
\end{equation}
The round factor is omitted for $n=0$. Each $L_i$ is nonempty,
join-irreducible and not a round sphere. The round factor is maximal.
The factors are unique as subsets up to permutation of the $L_i$.
Every isometry preserves this decomposition up to such a permutation.
\end{theorem}
\begin{proof}
The assertion for the empty link is immediate. For the
finite-dimensional case see also Caprace
\cite[Proposition~III.9]{Cap14}. We explain why the rank hypothesis
holds in that case. If a convex subset of a normed space has affine
dimension at least $m\ge1$ and embeds isometrically in $C_0(L)$, choose
a compact $m$-simplex in it. By passing to a smaller simplex we may
suppose its image avoids the vertex. The radii of the image then
lie in a compact interval $[r,R]$ with $r>0$, and its directions
form a compact subset $K\subseteq L$. Away from the vertex the
cone coordinates are homeomorphic to product coordinates by
\eqref{eq:cone}. The product bound for covering dimension now gives
\[
 m\le\dim([r,R]\times K)\le 1+\dim K\le 1+\dim L.
\]
This bounds the affine rank of the cone
(Definition~\ref{def:affine}).

Apply Foertsch--Lytchak \cite[Theorem~1.1]{FL08} to obtain a splitting
\[
 C_0(L)\iso\R^n\lp Z_1\lp\cdots\lp Z_k
\]
with nontrivial irreducible non-Euclidean $Z_i$. By
Lemma~\ref{lem:conefactors} each $Z_i$ is a cone $C_0(L_i)$ at the
corresponding coordinate of the original vertex. A nontrivial join
splitting of $L_i$ would split $Z_i$ by \eqref{eq:conejoin}, and a
round $L_i$ would make $Z_i$ Euclidean. Taking unit directions gives
\eqref{eq:spherical}.

Conversely, in a decomposition of the indicated type the cone over
each $L_i$ is irreducible. Indeed a nontrivial product splitting
would, by the lemma and \eqref{eq:conejoin}, give a join splitting
with two nonempty links. Thus any two such join decompositions induce
product decompositions to which uniqueness applies. The non-Euclidean
fibers through the vertex agree up to permutation and determine the
Euclidean fiber as well (Section~\ref{sec:finite-rank}). Their unit
points recover the actual subsets of $L$. Any round join factor gives
a Euclidean factor whose fiber through the vertex is contained in the
canonical Euclidean fiber, as one sees by decomposing the complement
and combining the Euclidean blocks. This proves maximality. Finally,
every isometry of $L$ extends radially to an isometry fixing the vertex.
\end{proof}

\begin{corollary}[Compact links]\label{cor:compact}
Every compact angular $\CAT(1)$ link has the finite canonical
decomposition \eqref{eq:spherical}, without a dimension assumption.
\end{corollary}
\begin{proof}
Suppose $L\ne\varnothing$. The closed ball of radius $R$ about the
vertex is the continuous image of $[0,R]\times L$. Every bounded
set lies in such a ball, so $C_0(L)$ is proper. Lytchak
\cite[Theorem~D]{L26} gives a decomposition
\[
 C_0(L)\iso\R^n\lp\prod_{i\in I}^{\ell^2}(Z_i,v_i)
\]
with $n<\infty$, $I$ at most countable, and nontrivial irreducible
non-Euclidean factors. We take the coordinates of the vertex as
basepoints, centering the Euclidean factor at zero.

By Lemma~\ref{lem:conefactors} each $Z_i$ is a cone. In particular
we can choose a unit point in each factor slice through the vertex.
Two such points belonging to different slices have distance $\sqrt2$.
Compactness of the closed unit ball therefore forces $I$ to be finite.
We now recover the join and its uniqueness as in the proof of
Theorem~\ref{thm:spherical}. The empty link gives the one-point cone.
\end{proof}

For related results on spherical joins see \cite{L05}.

\Needspace{9\baselineskip}

\section{Busemann products}\label{sec:metric}
There are two natural ways to count motion in the common height
direction only once. We can subtract the repeated contribution from
the squared speed of a curve or from the squared distance between
successive points of a chain. The second procedure gives a cost
which may violate the triangle inequality. To compare the resulting
metrics we first synchronize paths in the factors and then study
the effect of moving all coordinates toward their poles for the
same time. Finally we use an energy comparison to obtain geodesics
without assuming properness.

\subsection{The length and chain metrics}\label{sec:lengthchains}
In this section the factors are complete $\CAT(-1)$ spaces unless
otherwise specified.
We use the existence and uniqueness of rays from any point to a
prescribed ideal point in a complete $\CAT(0)$ space
\cite[Chapter~II.8]{BH99}.

\begin{definition}[Marking]\label{def:marking}
A \emph{Busemann-marked space} is a triple $(X,\omega,b_X)$, where
$\omega\in\bd X$ and
\[
 b_X(x)=\lim_{T\to\infty}\bigl(d_X(x,c(T))-T\bigr)+c_0
\]
for a unit-speed ray $c$ ending at $\omega$ and a chosen constant $c_0$.
A marked isometry preserves the Busemann function and hence its pole.
For $t\ge0$ write $\phi_t^Xx$ for the point at time $t$ on the ray
from $x$ to $\omega$. Then $b_X(\phi_t^Xx)=b_X(x)-t$.
Only nonnegative flow times are available in general.
\end{definition}

\begin{definition}[Busemann product]\label{def:product}
For two marked spaces put
\begin{equation}\label{eq:S}
 S=X\bx Y=\{(x,y):b_X(x)=b_Y(y)\},\qquad h(x,y)=b_X(x)=b_Y(y).
\end{equation}
For $p=(p_X,p_Y)$ and $q=(q_X,q_Y)$ write
\[
\begin{aligned}
 d_2(p,q)^2&=d_X(p_X,q_X)^2+d_Y(p_Y,q_Y)^2,\\
 d_\infty(p,q)&=\max\{d_X(p_X,q_X),d_Y(p_Y,q_Y)\}.
\end{aligned}
\]
A path $\gamma=(\alpha,\beta)$ in $S$ is admissible if it is absolutely
continuous in $d_2$ on a compact interval. With $h_\gamma=h\circ\gamma$,
define
\begin{equation}\label{eq:action}
 v_*(\gamma)^2=|\dot\alpha|^2+|\dot\beta|^2-|h_\gamma'|^2,\qquad
 L_*(\gamma)=\int v_*(\gamma),\qquad
 d_*(p,q)=\inf_{\gamma:p\leadsto q}L_*(\gamma).
\end{equation}
Metric speeds exist almost everywhere \cite[Section~1.1]{AGS08}.
Since Busemann functions are $1$-Lipschitz,
\begin{equation}\label{eq:speedbounds}
 \max\{|\dot\alpha|,|\dot\beta|\}\le v_*(\gamma)
 \le\sqrt{|\dot\alpha|^2+|\dot\beta|^2}.
\end{equation}
The identification of the integrand with the metric speed for $d_*$
will follow in Theorem~\ref{thm:chains}.
\end{definition}

\begin{definition}[Chain metrics]\label{def:chains}
For $p,q\in S$, put
\begin{equation}\label{eq:rho}
 \rho(p,q)=\sqrt{d_2(p,q)^2-(h(p)-h(q))^2}.
\end{equation}
Let $d_{\mathrm{ch}}(p,q)$ be the infimum of
$\sum_{j=0}^{N-1}\rho(z_j,z_{j+1})$ over finite chains in $S$ from
$z_0=p$ to $z_N=q$. For $\varepsilon>0$ let $d_\varepsilon$ be the
same infimum with each step of cost less than $\varepsilon$. Set
$d_0=\lim_{\varepsilon\downarrow0}d_\varepsilon
=\sup_{\varepsilon>0}d_\varepsilon$.
\end{definition}

The Lipschitz bound on both markings gives $d_\infty\le\rho\le d_2$.
Nevertheless the triangle inequality can fail. Take two identical
infinite tripods, mark the downward ends and place both branch
points at height $-1$. Let $p,q$ be diagonal points on distinct
upward branches at height zero and $z$ the pair of branch points.
In each factor the segment joining the two coordinates passes
through the branch point. Thus
\[
 \rho(p,z)=\rho(z,q)=\sqrt{1+1-1}=1,\qquad
 \rho(p,q)=\sqrt{4+4}=2\sqrt2 .
\]
In particular, inserting a vertex can strictly decrease the total cost.

\subsection{A Busemann flow estimate}\label{sec:flow}
To synchronize paths we shall let the time of the flow vary along
each path. The following estimate separates the change of height
from the remaining contribution to the squared speed.

\begin{lemma}[Flow estimates]\label{lem:flow}
In a factor write $b$ for the marking and $\phi$ for its flow.
For $\Delta=b(u)-b(v)$ and $a,c\ge0$,
\begin{equation}\label{eq:flowfinite}
 \cosh d(\phi_a u,\phi_c v)
 \le\cosh(\Delta-a+c)
 +e^{-a-c}\bigl(\cosh d(u,v)-\cosh\Delta\bigr).
\end{equation}
For an absolutely continuous path $x$ and nonnegative absolutely
continuous function $a$ let $f=b\circ x$. Then $y(s)=\phi_{a(s)}x(s)$
is absolutely continuous and almost everywhere
\begin{equation}\label{eq:flowdiff}
 |\dot y|^2\le(f'-a')^2+e^{-2a}\bigl(|\dot x|^2-|f'|^2\bigr).
\end{equation}
\end{lemma}
\begin{proof}
Join $u,v$ to $c_\omega(T)$ on a fixed ray toward the pole and put
\[
 A_T=d(u,c_\omega(T)),\qquad B_T=d(v,c_\omega(T)),\qquad D=d(u,v).
\]
For large $T$ take points at distances $a,c$ from $u,v$ along these
two sides. Let $\theta_T$ be the angle at the far vertex of the
comparison triangle in $\Hyp^2$, and let $D_T$ denote the distance
between the comparison points. Applying the hyperbolic cosine law
before and after shortening the sides gives
\[
\begin{aligned}
 \cosh D-\cosh(A_T-B_T)
   &=\sinh A_T\sinh B_T(1-\cos\theta_T),\\
 \cosh D_T-\cosh(A_T-B_T-a+c)
   &=\sinh(A_T-a)\sinh(B_T-c)(1-\cos\theta_T).
\end{aligned}
\]
Eliminating $1-\cos\theta_T$ yields
\[
\begin{aligned}
 \cosh D_T={}&\cosh(A_T-B_T-a+c)\\
 &+\frac{\sinh(A_T-a)\sinh(B_T-c)}{\sinh A_T\sinh B_T}
    \bigl(\cosh D-\cosh(A_T-B_T)\bigr).
\end{aligned}
\]
By $\CAT(-1)$ comparison the actual distance is at most $D_T$.

We recall why the side points converge to $\phi_a u$ and $\phi_c v$
without local compactness. Let $\eta$ be the pole ray from $u$ and
$M=d(u,c_\omega(0))$. The function $T\mapsto d(\eta(T),c_\omega(T))$
is convex and bounded above by asymptoticity, hence nonincreasing.
In particular $d(\eta(T),c_\omega(T))\le M$. Compare the segments
from $u$ to $c_\omega(T)$ and to $\eta(T)$ at fraction $a/A_T$.
Their points are at distance at most $aM/A_T$, and the second point
is $\eta(aT/A_T)$. Since $|A_T-T|\le M$, the first point has distance
at most
\[
 \frac{aM}{A_T}+a\left|\frac{T}{A_T}-1\right|\le \frac{2aM}{A_T}
\]
from $\eta(a)$. The argument at $v$ is the same. Now $A_T-B_T\to
\Delta$ by the Busemann limit and the two ratios of hyperbolic
sines tend to $e^{-a}$ and $e^{-c}$. This proves \eqref{eq:flowfinite}.

For equal flow times $a=c=t$, the right-hand side of
\eqref{eq:flowfinite} is at most $\cosh D$, since $|\Delta|\le D$.
Thus fixed-time flow is nonexpanding. Motion on a single flow line
has unit speed, so for $y(s)=\phi_{a(s)}x(s)$ we have
\[
 d(y(s),y(t))\le d(x(s),x(t))+|a(s)-a(t)|.
\]
This gives absolute continuity. To obtain the speed estimate put
$\Delta_\delta=f(s)-f(s+\delta)$ and $D_\delta=d(x(s),x(s+\delta))$.
By \eqref{eq:flowfinite},
\[
\begin{aligned}
 \cosh d(y(s),y(s+\delta))
 &\le \cosh\bigl(\Delta_\delta-a(s)+a(s+\delta)\bigr)\\
 &\quad +e^{-a(s)-a(s+\delta)}
          \bigl(\cosh D_\delta-\cosh\Delta_\delta\bigr).
\end{aligned}
\]
At almost every $s$ the metric speeds and ordinary derivatives
exist. There $\Delta_\delta=-f'(s)\delta+o(\delta)$ and
$D_\delta=|\dot x|(s)|\delta|+o(|\delta|)$, with the corresponding
expansions for $a$ and $y$. Subtracting $1$, dividing by
$\delta^2/2$ and using $\cosh r=1+r^2/2+o(r^2)$ gives
\eqref{eq:flowdiff} as $\delta\to0$.
\end{proof}

\subsection{Synchronized paths and the product metric}\label{sec:sync}
We treat all finite products at once. Let $X_1,\ldots,X_m$ be
Busemann-marked complete $\CAT(-1)$ spaces with $m\ge2$. Write $S$ for
the set of tuples of common height $h$, and $d_2,d_\infty$ for the
ordinary Euclidean and maximum product distances. The set $S$ is
nonempty since all pole rays attain sufficiently negative heights.
For an absolutely continuous path $x$ in $S$ put $g=h\circ x$.
Extend \eqref{eq:action} and \eqref{eq:rho} by setting
\[
 v_m(x)^2=\sum_i|\dot x_i|^2-(m-1)|g'|^2,\qquad
 \rho(p,q)^2=d_2(p,q)^2-(m-1)\Delta^2,\quad \Delta=h(q)-h(p).
\]
Write $L_*(x)=\int v_m(x)$, let $d_*$ be its infimum over admissible
paths between given endpoints and use Definition~\ref{def:chains}
for the chain distances.
For a single factor use its original metric and marking.

\begin{proposition}[Comparison path]\label{prop:sync}
Any $p,q\in S$ can be joined by a Lipschitz path $\widehat u$ satisfying
\begin{equation}\label{eq:path}
 L_*(\widehat u)\le\rho(p,q).
\end{equation}
\end{proposition}
\begin{proof}
We first synchronize arbitrary absolutely continuous factor paths
$u_i$ on a common interval. Write $b_i$ for the marking of $X_i$ and
$\phi^i$ for its flow. Put
\[
 f_i=b_i\circ u_i,\qquad k=\min_i f_i,\qquad
 F=\frac{\sum_i f_i-k}{m-1},\qquad \widehat u_i=\phi^i_{f_i-k}u_i .
\]
The synchronized paths all have height $k$. The function $F$ is
the average of the remaining heights after removing one minimum.
For two factors the path therefore follows the smaller height,
while the larger one will enter the estimate for its action.

Each flow time $f_i-k$ is nonnegative and absolutely continuous.
By Lemma~\ref{lem:flow} the paths $\widehat u_i$ are absolutely
continuous and
\[
 |\dot{\widehat u}_i|^2
 \le |k'|^2+e^{-2(f_i-k)}\bigl(|\dot u_i|^2-|f_i'|^2\bigr)
 \le |k'|^2+|\dot u_i|^2-|f_i'|^2
\]
almost everywhere, since $|f_i'|\le|\dot u_i|$. At a common point
of differentiability choose $j$ with $f_j=k$. Then $f_j'=k'$
because $f_j-k$ has a minimum there. This applies to every minimizing
index, regardless of how often the heights cross. Cauchy--Schwarz
gives
\[
 \sum_i |f_i'|^2-|k'|^2
 =\sum_{i\ne j}|f_i'|^2
 \ge \frac{1}{m-1}\left(\sum_{i\ne j} f_i'\right)^2
 =(m-1)|F'|^2 .
\]
Summing the flow estimates and subtracting $(m-1)|k'|^2$ now yields
\[
 v_m(\widehat u)^2
 \le \sum_i|\dot u_i|^2-\sum_i|f_i'|^2+|k'|^2
 \le \sum_i|\dot u_i|^2-(m-1)|F'|^2 .
\]

Take for $u_i$ the constant-speed segments from $p_i$ to $q_i$ on
$[0,1]$. All flow times are Lipschitz, so $\widehat u$ is Lipschitz
by the distance estimate in the proof of Lemma~\ref{lem:flow}.
At each endpoint the flow times vanish, and $F$ takes the prescribed
height there. Thus two applications of Cauchy--Schwarz give
\[
\begin{aligned}
 L_*(\widehat u)^2
 &\le\int_0^1 v_m(\widehat u)^2\,\dd t
 \le d_2(p,q)^2-(m-1)\int_0^1|F'|^2\,\dd t\\
 &\le d_2(p,q)^2-(m-1)|F(1)-F(0)|^2=\rho(p,q)^2 .
\end{aligned}
\]
This proves \eqref{eq:path}.
\end{proof}

\Needspace{7\baselineskip}
\begin{theorem}[Completeness]\label{thm:complete}
The product carries a complete length metric $d_*$ with
\begin{equation}\label{eq:bounds}
 d_\infty\le d_*\le\rho\le d_2\le\sqrt m\,d_\infty .
\end{equation}
It has the subspace topology, is contractible and is proper if all
factors are proper.
\end{theorem}
\begin{proof}
For each index $j$ we have
\[
 v_m(x)^2=|\dot x_j|^2+\sum_{i\ne j}\bigl(|\dot x_i|^2-|g'|^2\bigr)
 \ge |\dot x_j|^2.
\]
Integration gives the lower bound in \eqref{eq:bounds}, and
Proposition~\ref{prop:sync} gives $d_*\le\rho$. The remaining
inequalities follow from the definitions. In particular $d_*$
is finite and separates points. Symmetry follows by reversing paths,
and concatenation gives the triangle inequality.

For each admissible path the $d_*$-distance between the endpoints of
any subarc is bounded by its action. Summing over a partition and
taking the supremum shows that the $d_*$-length is at most the action.
Taking paths with action arbitrarily close to $d_*(p,q)$ proves the
length property, even before the identification of speeds.

The set $S$ is closed in the complete Euclidean product. The bounds
\eqref{eq:bounds} give completeness and equality of topologies. For
proper factors, a closed $d_*$-ball is a closed subset of a product
of compact factor balls, hence compact. Finally, the map $R$ given by
\begin{equation}\label{eq:retract}
 (z_i)_i\longmapsto
 \big(\phi^i_{b_i(z_i)-\min_j b_j(z_j)} z_i\big)_i
\end{equation}
fixes $S$ pointwise and is continuous by nonexpansion and unit-speed
dependence on the flow time. Fix $p_0\in S$. The geodesic contraction
$H$ of the ordinary product toward $p_0$ is continuous by $\CAT(0)$
convexity. Then $(p,t)\mapsto R(H(p,t))$ contracts $S$ to $p_0$.
\end{proof}

\subsection{Simultaneous flow and chain metrics}\label{sec:chains}
For $p,q\in S$ write $r=d_*(p,q)$ and $\Delta=h(q)-h(p)$.
Adding back the repeated height contribution to $r^2$ gives
\[
 J=J(p,q)=\sqrt{r^2+(m-1)\Delta^2}.
\]
This is the metric induced on the graph of
$\sqrt{m-1}\,h$ in $(S,d_*)\lp\R$. By \eqref{eq:bounds},
\[
 d_*\le J\le d_2\le\sqrt m\,d_*.
\]
The middle inequality amounts to $d_*\le\rho$. Our aim is to show
that $J$ and $d_2$ give the same lengths. For this we move every
coordinate toward its pole for time $a$, writing $\Phi_a$ for the
resulting map of $S$ into itself. The next lemma compares the
ambient distance \emph{after} this motion with $J$ \emph{before} it.

\begin{lemma}[Simultaneous flow]\label{lem:flow3}
For $a\ge0$,
\[
 d_2(\Phi_a p,\Phi_a q)\le \max\{J,\sqrt m(r-2a)\}.
\]
The smallest universal time guaranteeing $d_2(\Phi_a p,\Phi_a q)\le J$ for given
$m,r,\Delta$ is $a_*=(r-J/\sqrt m)/2$.
\end{lemma}
\begin{proof}
The case $p=q$ is immediate. Otherwise let $x$ be an admissible
path from $p$ to $q$ on $[0,1]$ with action length $L$ and height
$g=h\circ x$. We first construct a path joining the images of $p,q$
under a suitable common flow time. Put
\[
 v=v_m(x),\qquad s(t)=\int_0^t v(\tau)\,\dd\tau,\qquad
 u=\frac{\Delta}{L},\qquad \ell=h(p)+us .
\]
Thus $\ell$ interpolates between the endpoint heights linearly in
the accumulated action $s$. Since $|g'|\le v$, we have $|u|\le1$,
$g\ge h(p)-s$ and $g\ge h(q)-(L-s)$. It follows that
\[
 \ell-g\le\min\{(1+u)s,(1-u)(L-s)\}\le \frac L2(1-u^2).
\]
The last bound is obtained where the two affine functions of $s$
meet.

We replace $g$ by a convex combination of $g$ and $\ell$, translated
downward so that only nonnegative flow times are needed. Choose
\[
 c=\sqrt{u^2+(1-u^2)/m},\qquad
 B=\frac{1-1/m}{1+c},\qquad A=1-B .
\]
These constants satisfy
\[
 B(1-u^2)=1-c,\qquad
 A^2-B^2u^2=1-B(1+c)=1/m .
\]
The first identity shows that for $a_L=L(1-c)/2$ we have
\[
 k=Ag+B\ell-a_L\le g.
\]
Thus $y(t)=\Phi_{g(t)-k(t)}x(t)$ is well defined and absolutely
continuous. Its endpoints are $\Phi_{a_L}p$ and $\Phi_{a_L}q$.

The second identity makes the upper bound for the squared ambient
speed a perfect square. Indeed, summing \eqref{eq:flowdiff} and
bounding the exponential factors by one gives
\[
\begin{aligned}
 |\dot y|_{d_2}^2
 &\le m|k'|^2+\sum_i\bigl(|\dot x_i|^2-|g'|^2\bigr)\\
 &=v^2-|g'|^2+m(Ag'+Buv)^2=m(Av+Bu g')^2 .
\end{aligned}
\]
As $A>B|u|$ and $|g'|\le v$, the expression $Av+Bu g'$ is
nonnegative. Integration yields
\[
 d_2(\Phi_{a_L}p,\Phi_{a_L}q)
 \le \sqrt m(AL+Bu\Delta)=\sqrt m\,Lc
 =\sqrt{L^2+(m-1)\Delta^2}.
\]
Choose paths with $L\to r$. Then $a_L\to a_*$ and the last bound
tends to $J$. Continuity in the flow time proves the assertion at
$a_*$. For $a>a_*$ use coordinatewise nonexpansion. For $a<a_*$
the triangle inequality through the two points at time $a_*$ gives
\[
 d_2(\Phi_a p,\Phi_a q)\le J+2\sqrt m(a_*-a)=\sqrt m(r-2a).
\]

For sharpness take $m$ identical tripods marked at the downward end.
Choose diagonal points on distinct upward branches at heights
$(r-\Delta)/2$ and $(r+\Delta)/2$ above the branch point.
Projection to one factor gives a lower bound $r$ for their distance,
and the diagonal path through the branch points has action $r$.
After time $a$ their ambient distance is
$\sqrt m\max\{r-2a,|\Delta|\}$, which exceeds $J$ for $a<a_*$.
When $r=|\Delta|$ the required time is already zero.
\end{proof}

The tripod example in Section~\ref{sec:lengthchains} shows that
$\rho$-sums need not increase under refinement. We shall apply
refinement only to sums for genuine metrics. This will give
convergence along arbitrary fine partitions of the original
parameter interval.

\Needspace{7\baselineskip}
\begin{theorem}[Chain metrics and speed]\label{thm:chains}
For every $\varepsilon>0$, with mesh measured by $\rho$ or $d_2$,
\begin{equation}\label{eq:chain}
 d_{\rm ch}=d_\varepsilon=d_0=d_* .
\end{equation}
Every admissible curve $x$ satisfies almost everywhere
\begin{equation}\label{eq:speed}
 |\dot x|_{d_*}^2=v_m(x)^2=\sum_i|\dot x_i|^2-(m-1)|g'|^2.
\end{equation}
Its $\rho$-sums converge to $L_*(x)$ along every sequence of
partitions of vanishing time mesh.
\end{theorem}
\begin{proof}
For a metric $d$ write $L_d(x)$ for the length of $x$ and
$S_d(x,P)$ for the sum of the distances between successive vertices
of a partition $P$ of the parameter interval. By \eqref{eq:bounds}
an admissible path $x$ is absolutely continuous in $d_*,J$ and $d_2$.

Fix a partition $P$ of $x$ and $a>0$. By uniform continuity we can
refine $P$ to a partition $Q$ such that each $d_*$-step is less than
$a$. For every such step the time $a_*$ in Lemma~\ref{lem:flow3} is
at most half the $d_*$-step, hence less than $a$. Consequently
\[
 S_{d_2}(\Phi_a x,P)
 \le S_{d_2}(\Phi_a x,Q)
 \le S_J(x,Q)\le L_J(x).
\]
The refinement may depend on $a$. Keeping the original partition $P$
fixed, we can let $a\downarrow0$ on the left and then take the
supremum over $P$. This gives $L_{d_2}(x)\le L_J(x)$, with the
reverse inequality following from $J\le d_2$.

The argument applies on every subinterval. Thus the integrals of
the two metric speeds agree on every subinterval, so the speeds
agree almost everywhere. Computing each speed in its respective
Euclidean product gives
\[
 \sum_i|\dot x_i|^2=|\dot x|_{d_2}^2=|\dot x|_{J}^2
 =|\dot x|_{d_*}^2+(m-1)|g'|^2 .
\]
This proves \eqref{eq:speed} and in particular $L_{d_*}(x)=L_*(x)$.

Let $P_n$ be any sequence of partitions of vanishing time mesh.
For $d=d_2,J,d_*$ the sums $S_d(x,P_n)$ converge to $L_d(x)$.
Indeed, for any fixed partition we can approximate its vertices in
order by vertices of $P_n$. Continuity and the triangle inequality
bound the lower limit of $S_d(x,P_n)$ from below by the sum for
the fixed partition. The upper bound is immediate from the
definition of length.

For a pair of distinct points, $\rho^2-d_*^2=d_2^2-J^2$ gives
\[
 0\le \rho-d_*=\frac{d_2+J}{\rho+d_*}(d_2-J)\le \sqrt m(d_2-J)
\]
by \eqref{eq:bounds}. Summing along $P_n$ and using
$L_{d_2}(x)=L_J(x)$ proves that the $\rho$-sums converge to
$L_{d_*}(x)=L_*(x)$.

Finally, for any finite chain from $p$ to $q$ we have
\[
 d_*(p,q)\le\sum_j d_*(z_j,z_{j+1})\le\sum_j\rho(z_j,z_{j+1}).
\]
Thus $d_*\le d_{\rm ch}\le d_\varepsilon$. Conversely, along
each admissible connecting path $x$ the steps of sufficiently fine
partitions are smaller than $\varepsilon$ in $d_2$ and hence also
in $\rho$. Passing to the limit gives $d_\varepsilon(p,q)\le L_*(x)$
under either mesh restriction. Taking the infimum over $x$ and
then letting $\varepsilon\downarrow0$ proves \eqref{eq:chain}.
\end{proof}

\subsection{The marking and finite products}\label{sec:finite}
\begin{proposition}[Common marking and grouping]\label{prop:finite}
The common height $h$ is a Busemann function. For $d_*(x,z)\le R$,
\[
 d_*(x,\Phi_Tz)=T+h(x)-h(z)+O_{m,R}(e^{-2T})\qquad(T\to\infty).
\]
All groupings give the same marked metric, with the real line marked
by its coordinate as unit.
\end{proposition}
\begin{proof}
On the path $\delta_z(T)=\Phi_Tz$ each factor distance between
times $s,t$ equals $|s-t|$, as does the absolute height difference.
Thus $d_\infty$ and $\rho$ both give $|s-t|$, and \eqref{eq:bounds}
shows that $\delta_z$ is a unit-speed ray. These rays are asymptotic
by coordinatewise nonexpansion and $d_*\le d_2$.

Put $M=T+h(x)-h(z)$, $D_i=d_{X_i}(x_i,\phi^i_Tz_i)$ and
$d_T=d_*(x,\delta_z(T))$. For large $T$ we have $d_T\ge D_i\ge M>0$.
Since $d_T^2\le\sum_i D_i^2-(m-1)M^2$,
\[
 0\le d_T-M\le\sum_i\frac{D_i^2-M^2}{d_T+M}
 \le\sum_i(D_i-M)\longrightarrow0
\]
by the Busemann limits in the factors. Hence
$h(x)=h(z)+\lim_{T\to\infty}(d_T-T)$. For the rate, suppose
$d_*(x,z)\le R$. By convexity of the hyperbolic cosine and
\eqref{eq:flowfinite} with times $0,T$ we have
\[
 (D_i-M)\sinh M\le\cosh D_i-\cosh M\le e^{-T}(\cosh R-1).
\]
Since $M\ge T-R$, each summand $D_i-M$ is $O_R(e^{-2T})$.

Group the factors into $b$ nonempty blocks $I$, each carrying
its direct product metric $d_{*,I}$ and common marking. Equality
of the block heights is precisely the original synchronization
condition. By \eqref{eq:bounds} absolute continuity in the blocks
is equivalent to coordinatewise absolute continuity. For an
admissible path $x$ of height $g$ write $x_I$ for its projection
to a block. By \eqref{eq:speed} the grouped action has squared
integrand
\[
 \sum_I|\dot x_I|_{d_{*,I}}^2-(b-1)|g'|^2
 =\sum_i|\dot x_i|^2-
 \Bigl(\sum_I(|I|-1)+b-1\Bigr)|g'|^2=v_m(x)^2.
\]
Infimizing gives the same marked metric for every grouping and hence
every parenthesization. This argument requires no curvature bound
on intermediate products. For the unit, the map
$x\mapsto(x,b_X(x))$ identifies $X$ with $X\bx\R$, since the squared
speed in the line cancels the height correction in \eqref{eq:action}.
\end{proof}

\subsection{Geodesics without properness}\label{sec:geodesics}
For absolutely continuous paths on $[0,1]$ write
$E(u)=\tfrac12\int_0^1|\dot u|^2\,\dd t$ for the energy in the
respective space and $E_S$ for the energy in $d_*$. For a sequence
of paths of bounded energy starting near a fixed point, the heights
have a uniformly convergent subsequence. The main step is to show
that for a minimizing sequence this compactness of the real-valued
heights suffices to control all factor paths.

\begin{proposition}[Geodesics and compactness]\label{prop:compact}
The product is geodesic. If absolutely continuous paths $x^n:[0,1]\to S$
have endpoints $p_n\to p$, $q_n\to q$ and $E_S(x^n)\to d_*(p,q)^2/2$,
every subsequence has a further subsequence converging uniformly to
a constant-speed geodesic from $p$ to $q$. Every constant-speed geodesic has convex
height and is determined by its endpoints and height profile.
\end{proposition}
\begin{proof}
\emph{A midpoint estimate in one factor.}
Fix a factor $(X,d_X)$ and write $|ab|=d_X(a,b)$. By the $\CAT(0)$
four-point condition \cite[Proposition~II.1.11]{BH99}, the
quadrilateral $a,b,e,c$ admits a Euclidean comparison with the
same sides and no shorter diagonals. Thus
\[
 |ae|^2+|bc|^2-|ac|^2-|be|^2\le 2|ab|\,|ce|.
\]
Indeed, in the plane the left side is twice the scalar product of
the vectors from $a$ to $b$ and from $c$ to $e$. For the midpoints
$z$ of $[a,b]$ and $z'$ of $[c,e]$, squared-distance convexity
first on $[c,e]$ and then on $[a,b]$ gives
\[
\begin{aligned}
 4|zz'|^2
 &\le 2|zc|^2+2|ze|^2-|ce|^2\\
 &\le |ac|^2+|bc|^2+|ae|^2+|be|^2-|ab|^2-|ce|^2\\
 &\le 2|ac|^2+2|be|^2-(|ab|-|ce|)^2 .
\end{aligned}
\]
Apply this to $a=u(s)$, $b=v(s)$, $c=u(t)$, $e=v(t)$ for two
absolutely continuous paths $u,v$. Their pointwise midpoint path
$[u,v]_{1/2}$ and the distance function $d_X(u,v)$ are absolutely
continuous by convexity of distance and the triangle inequality.
Dividing by $4|s-t|^2$, passing to metric speeds and integrating gives
\[
 E([u,v]_{1/2})+\tfrac14 E(d_X(u,v))\le\tfrac12(E(u)+E(v)).
\]

\emph{Three comparison paths.}
Let $x^1,x^2$ be two finite-energy paths in $S$ with heights
$g_1,g_2$. Put $w_i=[x_i^1,x_i^2]_{1/2}$ and
$R_i=d_{X_i}(x_i^1,x_i^2)$. The factor midpoints need not have
equal heights. Use $k,F,\widehat w$ from the proof of
Proposition~\ref{prop:sync} for the paths $w_i$. The estimate there
and the midpoint estimate give
\[
\begin{aligned}
 E_S(\widehat w)+\tfrac14\sum_i E(R_i)
 &\le \sum_i\bigl(E(w_i)+\tfrac14 E(R_i)\bigr)-(m-1)E(F)\\
 &\le\tfrac12\sum_{j=1}^2\sum_i E(x_i^j)-(m-1)E(F).
\end{aligned}
\]
To compare the right-hand side with the energies in $S$ we have
to account for the height terms. Convexity of $b_i$ gives
$b_i(w_i)\le(g_1+g_2)/2$. The same bound holds for $F$, the average
of the largest $m-1$ heights. Hence
\[
 \kappa=F-\tfrac12\|g_1-g_2\|_\infty
 \le \tfrac12(g_1+g_2-|g_1-g_2|)=\min\{g_1,g_2\}.
\]
Lower each $x^j$ to this height by putting $y^j=\Phi_{g_j-\kappa}x^j$.
By \eqref{eq:flowdiff} and \eqref{eq:speed} we obtain
\[
 |\dot y^j|_{d_*}^2
 \le |\kappa'|^2+\sum_i\bigl(|\dot x_i^j|^2-|g_j'|^2\bigr)
 = |\kappa'|^2+|\dot x^j|_{d_*}^2-|g_j'|^2 .
\]
The translation by a constant ensures $E(\kappa)=E(F)$, so
$E_S(y^j)\le E_S(x^j)-E(g_j)+E(F)$. Adding both inequalities
with weight $(m-1)/2$ to the estimate for $\widehat w$ cancels
$E(F)$. Since $\sum_i E(x_i^j)=E_S(x^j)+(m-1)E(g_j)$, the
remaining height terms cancel as well. We conclude that
\begin{equation}\label{eq:three}
 E_S(\widehat w)+\tfrac{m-1}{2}\sum_{j=1}^2 E_S(y^j)
 +\tfrac14\sum_i E(R_i)\le\tfrac m2\sum_{j=1}^2 E_S(x^j).
\end{equation}

\emph{Compactness.}
Set $r=d_*(p,q)$ and $g_n=h\circ x^n$. Discarding finitely many
terms, we may assume the energies are uniformly bounded. Since
$g_n(0)\to h(p)$ and
\[
 |g_n(t)-g_n(s)|^2\le 2E_S(x^n)|t-s|,
\]
Arzel\`a--Ascoli gives a uniformly convergent subsequence of heights
within any given subsequence. We retain the notation $x^n$ for
the corresponding paths.

Apply \eqref{eq:three} to $x^n,x^{n'}$ as $n,n'\to\infty$. At time
zero the factor midpoints converge to $p_i$. Thus $k(0),F(0)$
tend to $h(p)$, and so does $\kappa(0)$ because
$\|g_n-g_{n'}\|_\infty\to0$. All initial flow times tend to zero.
The analogous assertion holds at time one. By \eqref{eq:bounds}
the three comparison paths therefore have endpoints tending to
$p,q$. Each of their energies has lower limit at least $r^2/2$,
since every admissible path $z$ satisfies
\[
 2E_S(z)\ge L_{d_*}(z)^2\ge d_*(z(0),z(1))^2 .
\]
The three weights in \eqref{eq:three} sum to $m$, and the right
hand side tends to $mr^2/2$. It follows that $\sum_i E(R_i)\to0$.
Now
\[
 \sup_t d_{X_i}(x_i^n(t),x_i^{n'}(t))
 \le d_{X_i}((p_n)_i,(p_{n'})_i)+\sqrt{2E(R_i)}\longrightarrow0.
\]
By \eqref{eq:bounds} the paths are uniformly Cauchy in $S$, hence
converge uniformly to a path $x$ by completeness.

Put $v_n=|\dot x^n|_{d_*}$. The inequalities
$d_*(p_n,q_n)\le\int_0^1 v_n\le\sqrt{2E_S(x^n)}$ imply
$\int_0^1 v_n\to r$. Expanding $\int_0^1(v_n-r)^2$ now gives
$v_n\to r$ in $L^2$. For $s<t$ we obtain
\[
 d_*(x(s),x(t))\le\lim_{n\to\infty}\int_s^t v_n(\tau)\,\dd\tau
 =r(t-s).
\]
Equality follows from the triangle inequality through $x(s),x(t)$
and the endpoint distance $r$. Thus $x$ is a constant-speed geodesic.

\emph{Existence.}
Choose admissible paths from $p$ to $q$ with actions $L_n\to r$.
By Theorem~\ref{thm:chains} these are their $d_*$-lengths. For each
nonconstant path $z$ on $[a,b]$ use the parameter
$\sigma(t)=L_{d_*}(z|_{[a,t]})/L_{d_*}(z)$. This is a continuous
nondecreasing surjection onto $[0,1]$. The path $z$ is constant
on the fibers of $\sigma$, so $z=\widetilde z\circ\sigma$ with
$\widetilde z$ Lipschitz of constant $L_{d_*}(z)$. Partitions
correspond in both directions by taking images or ordered preimages
and discarding repetitions. Hence the length is unchanged, and
the speed of $\widetilde z$ equals its Lipschitz bound almost
everywhere. These parametrizations are admissible by \eqref{eq:bounds}
and have energy $L_n^2/2$, with constant paths treated separately.
Compactness as proved above gives a geodesic from $p$ to $q$.
By Cauchy--Schwarz the minimum energy is $r^2/2$, attained precisely
by constant-speed geodesics.

\emph{The height profile.}
Suppose the height $g$ of a constant-speed geodesic exceeds an
affine chord $\ell$ somewhere on the chord interval. Take a component
$(a,b)$ of $\{g>\ell\}$ there and lower the geodesic by $g-\ell$
on this component, leaving it unchanged elsewhere. The endpoints
are preserved. By the same lowering estimate as for $y^j$ the
change in energy is at most
\[
 \tfrac12\int_a^b (|\ell'|^2-|g'|^2)\,\dd t
 =-\tfrac12\int_a^b |g'-\ell'|^2\,\dd t<0 .
\]
Here the cross term vanishes since $\ell'$ is constant and $g-\ell$
vanishes at both ends. Strict inequality follows from positivity
inside. This contradicts minimality and proves convexity of $g$.

Finally, suppose two geodesics have the same endpoints and height
profile. The translation in $\kappa$ vanishes, and all three
comparison paths have the original endpoints. Each therefore has
energy at least $r^2/2$. Equation~\eqref{eq:three} forces $E(R_i)=0$
for all $i$. As $R_i(0)=0$, the geodesics agree in every factor.
\end{proof}

\Needspace{8\baselineskip}
\begin{proposition}[Products of nonpositively curved spaces]\label{prop:cat0}
Let $X_1,\ldots,X_m$ be complete $\CAT(0)$ spaces with Busemann
markings, where $2\le m<\infty$. Form $S$ with the common height $h$
and the metrics defined above. Then the following conclusions hold.
\begin{enumerate}
\item All conclusions of Theorem~\ref{thm:complete} hold. In particular,
$d_*$ is a complete length metric satisfying \eqref{eq:bounds}.
\item Theorem~\ref{thm:chains} holds with either mesh convention,
including the speed formula and convergence of the $\rho$-sums.
\item Proposition~\ref{prop:finite} holds without the exponential rate.
The common height is a Busemann function, with
\[
 d_*(x,\Phi_T z)=T+h(x)-h(z)+o(1)\qquad(T\to\infty).
\]
All groupings give the same marked metric, with the marked line as unit.
\item Proposition~\ref{prop:compact} holds in full. In particular, $S$
is geodesic, and every constant-speed geodesic has convex height
and is determined by its endpoints and its height profile.
\end{enumerate}
\end{proposition}
\begin{proof}
\emph{The flow estimate.}
We first obtain the Euclidean counterpart of Lemma~\ref{lem:flow}.
Fix $u,v$ and put $\beta=b(u)-b(v)$ in one factor. The Busemann limit along the pole
ray from $u$ \cite[Chapter~II.8]{BH99} gives
$d_X(\phi_Ru,v)=R-\beta+o(1)$. Squared-distance convexity on
$[u,\phi_Ru]$ at fraction $s/R$ gives
\[
 d_X(\phi_su,v)^2\le
 (1-s/R)d_X(u,v)^2+(s/R)d_X(\phi_Ru,v)^2-(s/R)(1-s/R)R^2 .
\]
Letting $R\to\infty$ yields
$d_X(\phi_su,v)^2\le d_X(u,v)^2-2s\beta+s^2$. Applying this estimate
in turn to $v$ with $b(v)-b(\phi_su)=s-\beta$ gives
\[
 d_X(\phi_su,\phi_t v)^2\le d_X(u,v)^2-\beta^2+(\beta-s+t)^2 .
\]
Equal times give nonexpansion. Thus for an absolutely continuous
path $x$ and a nonnegative absolutely continuous function $a$, the
path $y(s)=\phi_{a(s)}x(s)$ is absolutely continuous, as in
Lemma~\ref{lem:flow}. Write $f=b\circ x$. Applying the last inequality
to $x(s),x(s+\delta)$ with flow times $a(s),a(s+\delta)$, dividing
by $\delta^2$ and passing to the limit gives, almost everywhere,
\[
 |\dot y|^2\le (f'-a')^2+|\dot x|^2-|f'|^2 .
\]

\emph{The metric and its speed.}
For an absolutely continuous height $k\le f$, setting $a=f-k$ bounds the
squared speed by $|k'|^2+|\dot x|^2-|f'|^2$. This is precisely the
bound used to synchronize the factor paths in
Proposition~\ref{prop:sync} and to change the height profile in
Lemma~\ref{lem:flow3}. Both proofs therefore apply, as do the
proofs of Theorems~\ref{thm:complete} and~\ref{thm:chains}. This
proves (i) and (ii).

\emph{The marking and geodesics.}
The bounds \eqref{eq:bounds} again make $T\mapsto\Phi_T z$ a
unit-speed ray. Put $\Delta=h(x)-h(z)$ and $M=T+\Delta>0$ for
large $T$. Applying the two-time estimate with $s=0$ and $t=T$
in each factor gives
\[
 M^2\le d_*(x,\Phi_Tz)^2\le\rho(x,\Phi_Tz)^2
 \le M^2+\sum_i\bigl(d_{X_i}(x_i,z_i)^2-\Delta^2\bigr).
\]
Dividing the excess over $M^2$ by $d_*(x,\Phi_Tz)+M\ge2M$ gives
the stated limit. The grouping and unit arguments in
Proposition~\ref{prop:finite} use only \eqref{eq:bounds} and the
speed formula, proving (iii).

For (iv), the midpoint estimate in Proposition~\ref{prop:compact}
uses only $\CAT(0)$ comparison in each factor. Convexity of the
Busemann functions and the bound for lowering a path to height $k$
give the same three comparison paths and the energy inequality
\eqref{eq:three}. The compactness and existence arguments now apply
unchanged. Lowering a geodesic to an affine chord of its height
again proves convexity, and \eqref{eq:three} gives uniqueness for
fixed endpoints and height profile.
\end{proof}

The exponential rate in Proposition~\ref{prop:finite} can fail.
Take one Euclidean plane with linear height and $m-1$ marked lines.
The product reduces to the plane, and simultaneous flow is translation.
For two points of equal height at distance $r>0$ we have
\[
 d_*(x,\Phi_Tz)-T=\sqrt{T^2+r^2}-T\sim\frac{r^2}{2T}.
\]
In this example $d_2(\Phi_a p,\Phi_a q)=J$ for every $a\ge0$,
with $J$ as in Lemma~\ref{lem:flow3}. Indeed, for arbitrary points $p,q$ at distance $r$
with $\Delta=h(q)-h(p)$, the horizontal displacement is
$\sqrt{r^2-\Delta^2}$. The squared ambient distance after any
common flow time is therefore $r^2-\Delta^2+m\Delta^2=J^2$.

\Needspace{9\baselineskip}

\section{Exponential warped products}\label{sec:AB}

The exponential extension of a complete $\CAT(0)$ space has a
distinguished family of vertical lines. Their positive endpoints,
with the exact \HM{} metric at the common negative end, recover the
base isometrically. We first establish the distance formula underlying
this observation. We then prove a converse for an arbitrary complete
$\CAT(-1)$ space and, finally, use the warped product theorem of
Alexander--Bishop to treat Busemann products with one exponential
extension as a factor.

\subsection{The exponential extension}\label{sec:extension}
\begin{definition}[Exponential extension]\label{def:H}
For a complete $\CAT(0)$ space $(Z,d_Z)$ let $\HH(Z)=\R\times Z$
with the distance $d_H$ induced by assigning each absolutely
continuous curve $(h,z)$ the length
\begin{equation}\label{eq:H-action}
 L_H(h,z)=\int\sqrt{|h'|^2+e^{2h}|\dot z|^2}\,\dd t .
\end{equation}
Equivalently, $y=e^{-h}$ gives the length element
$(\dd y^2+\dd s_Z^2)/y^2$. We mark the common negative end
$\omega$ of the vertical lines and use $h$ as the Busemann function.
\end{definition}

For $Z$ a point this is the marked line. Otherwise
Alexander--Bishop \cite[Definition~2.1 and Theorem~2.2]{AB16}
give $\CAT(-1)$ (see also \cite{AB98,AB04}). Indeed the base $\R$ is
$\CAT(-1)$ and $f(h)=e^h$ is positive, Lipschitz on bounded sets
and satisfies $f''-f=0$. The required fiber bound is
$-(\inf f)^2=0$.

\begin{lemma}[Distance formula]\label{lem:H-distance}
For $p=(h,z)$ and $q=(k,w)$ in $\HH(Z)$,
\begin{equation}\label{eq:H-cosh}
 \cosh d_H(p,q)=\cosh(h-k)+\tfrac12 e^{h+k}d_Z(z,w)^2.
\end{equation}
In particular,
\begin{equation}\label{eq:sameheight}
 d_H((h,z),(h,w))=2\operatorname{arsinh}\bigl(e^h d_Z(z,w)/2\bigr).
\end{equation}
The space $\HH(Z)$ is complete and is proper if and only if $Z$ is proper.
\end{lemma}
\begin{proof}
Let $D=d_Z(z,w)$ and let $c:[0,D]\to Z$ be the unit-speed segment
from $z$ to $w$, with the evident interpretation for $D=0$.
By \eqref{eq:H-action} the strip over this segment, with its intrinsic
metric, is the vertical strip $0\le u\le D$ in the hyperbolic upper
half-plane. The coordinates are $(u,Y)=(u,e^{-h})$ above $c(u)$.
The hyperbolic geodesic from $(0,e^{-h})$ to $(D,e^{-k})$ stays in
this strip, giving an upper bound for $d_H(p,q)$.

Conversely, send any competing curve $(u(t),\zeta(t))$ to the curve
\[
 t\longmapsto \bigl(d_Z(z,\zeta(t)),e^{-u(t)}\bigr)
\]
in the full upper half-plane. Since distance to $z$ is $1$-Lipschitz,
the absolute derivative of the first coordinate is bounded almost
everywhere by $|\dot\zeta|(t)$. Thus the new curve has at most the
length of the original one and joins the prescribed model endpoints.
This gives the reverse inequality. The hyperbolic distance formula
now reads
\[
 \cosh d_H(p,q)
 =1+\frac{(e^{-h}-e^{-k})^2+D^2}{2e^{-h}e^{-k}}
 =\cosh(h-k)+\tfrac12 e^{h+k}D^2 .
\]
Applying the same argument to any subsegment of $c$ shows that the
whole strip is isometrically embedded. At equal heights use
$\cosh d-1=2\sinh^2(d/2)$ to obtain \eqref{eq:sameheight}.

If $(h_n,z_n)$ is Cauchy for $d_H$, then the heights are Cauchy
since $|h-k|\le d_H(p,q)$. In particular $|h_n|\le M$ for some $M$.
Writing $d_{nm}=d_H((h_n,z_n),(h_m,z_m))$, we have
\[
 d_Z(z_n,z_m)^2
 =2e^{-h_n-h_m}\bigl(\cosh d_{nm}-\cosh(h_n-h_m)\bigr)
 \le 2e^{2M}(\cosh d_{nm}-1).
\]
Hence $(z_n)$ is Cauchy in $Z$. Completeness gives limits in both
coordinates, and \eqref{eq:H-cosh} gives convergence in $\HH(Z)$.

For properness, a point $(h,z)$ in the closed ball of radius $R$
about $(h_0,z_0)$ satisfies
\[
 |h-h_0|\le R,\qquad
 d_Z(z_0,z)^2\le 2e^{-2h_0+R}(\cosh R-1).
\]
If $Z$ is proper, the ball is therefore a closed subset of a compact
coordinate product. Conversely the horosphere at height zero is
closed in $\HH(Z)$. Its induced metric is the strictly increasing
unbounded continuous transform $2\operatorname{arsinh}(d_Z/2)$ of
$d_Z$, which preserves bounded sets and topology. Thus properness
of $\HH(Z)$ implies properness of $Z$.
\end{proof}

To check the normalization of the marking, fix $z_0\in Z$ and take
the unit-speed ray $c(T)=(-T,z_0)$. Formula~\eqref{eq:H-cosh} gives
\[
 \cosh d_H((h,z),c(T))
 =\cosh(T+h)+\tfrac12e^{h-T}d_Z(z,z_0)^2 .
\]
The ratio of the right-hand side to $\cosh(T+h)$ tends to one.
Consequently $d_H((h,z),c(T))=T+h+o(1)$ and the Busemann function
defined by $c$ is precisely $h$.

\begin{lemma}[Ideal boundary]\label{lem:H-boundary}
The ideal boundary of $\HH(Z)$ is $Z\cup\{\omega\}$, with $z$
the positive endpoint of $t\mapsto(t,z)$.
\end{lemma}
\begin{proof}
By \eqref{eq:sameheight} the distance between two verticals at
height $t$ tends to zero as $t\to-\infty$ and, for distinct base
points, tends to infinity as $t\to+\infty$. It remains to see that
the verticals account for the entire ideal boundary.

Let $\gamma(t)=(h(t),z(t))$, $t\ge0$, be a unit-speed ray and put
$z_0=z(0)$. If $z(t)$ is constant, the ray is vertical. Otherwise
we develop its initial segments into hyperbolic strips. For each
$T>0$ the strip over $[z_0,z(T)]$ contains a geodesic joining the
endpoints of $\gamma|_{[0,T]}$, by Lemma~\ref{lem:H-distance}.
Uniqueness of segments implies that this is the given initial segment.
Since the horizontal coordinate along a hyperbolic geodesic in the
upper half-plane is monotone, we have
\[
 z(s)\in[z_0,z(t)]\quad(0\le s\le t),\qquad
 [z_0,z(s)]\subseteq[z_0,z(t)] .
\]
In particular, the arclength coordinates of these base segments,
measured from $z_0$, agree on overlaps.

Set $r(t)=d_Z(z_0,z(t))$. Nestedness gives
$d_Z(z(s),z(t))=r(t)-r(s)$ for $s\le t$, so \eqref{eq:H-cosh} shows
that the single curve
\[
 \widetilde\gamma(t)=\bigl(r(t),e^{-h(t)}\bigr)
\]
preserves the distances between all points of the ray. This
nonvertical hyperbolic ray lies on a Euclidean semicircle orthogonal
to the real axis. It approaches a finite ideal point $(r_\infty,0)$.
In particular $r(t)$ has a finite limit. The distance identity for
$z(s),z(t)$ makes $z(t)$ Cauchy as $t\to\infty$.

Completeness of $Z$ gives a limit $z_\infty\in Z$. Passing to the
limit in the segment identity puts every $z(s)$ on $[z_0,z_\infty]$.
In the strip over this segment, $\widetilde\gamma$ and the positive
vertical above $z_\infty$ have the same ideal endpoint and are
therefore asymptotic. This proves the assertion without a compactness
assumption on the base.
\end{proof}

\subsection{The exact Hamenst\"adt metric}\label{sec:hame}
\begin{definition}[Visibility]\label{def:visibility}
A space is \emph{visual at $o$} if every point is within a fixed
finite distance of a ray from $o$. A complete $\CAT(-1)$ space is
\emph{strongly visible at $\omega$} if every point lies on a line
with one end $\omega$, or equivalently if every ray toward $\omega$
extends to a line. This implies visuality by thin triangles.
\end{definition}

\begin{definition}[Boundary metrics]\label{def:boundarymetrics}
Let $X$ be complete $\CAT(-1)$, $b$ a Busemann function at $\omega$
and $o\in X$. Write $\rho_o(\xi,\eta)=e^{-(\xi|\eta)_o}$ for the
Bourdon metric. On $Z=\bd X\setminus\{\omega\}$ put
\begin{equation}\label{eq:Hamenstadt}
 r_{\omega,o}(\xi,\eta)=
 \frac{\rho_o(\xi,\eta)}{\rho_o(\xi,\omega)\rho_o(\eta,\omega)},
 \qquad r_b=e^{-b(o)}r_{\omega,o}.
\end{equation}
We call $r_b$ the \emph{exact \HM{} metric}.
\end{definition}

For the Bourdon metric see \cite{Bou95}, and for the horospherical
construction see \cite{Ham89,FR11}. Ptolemy's inequality for $\rho_o$
\cite{FS11}, applied to $\xi,\eta,\zeta,\omega$ and divided by
$\rho_o(\xi,\omega)\rho_o(\eta,\omega)\rho_o(\zeta,\omega)$, gives
the triangle inequality for $r_{\omega,o}$.

We record how the normalization enters the definition. Write
$\beta_\xi$ for the Busemann function at $\xi$ vanishing at $o$.
For distinct ends the change of basepoint in the Gromov product is
\[
 2\bigl((\xi|\eta)_p-(\xi|\eta)_o\bigr)
 =\beta_\xi(p)+\beta_\eta(p).
\]
Indeed the term measuring the distance between the two points
approaching the ends cancels, and the two remaining differences
converge to the indicated Busemann values. Substituting in
\eqref{eq:Hamenstadt} cancels the contributions of $\xi$ and $\eta$,
leaving
\[
 r_{\omega,p}=e^{\beta_\omega(p)}r_{\omega,o}
             =e^{b(p)-b(o)}r_{\omega,o}.
\]
Thus $r_b$ is independent of $o$, even when $b^{-1}(0)$ is empty,
and $r_{b+c}=e^{-c}r_b$.

For $\xi\in Z$ let $\ell_\xi$ be the line from $\omega$ to $\xi$
parametrized by $b(\ell_\xi(t))=t$. Existence and uniqueness hold
without properness \cite[\S2.3]{FS11}. We claim that
\begin{equation}\label{eq:paraboliclimit}
 r_b(\xi,\eta)=\lim_{t\to\infty}2e^{-t}
 \sinh\bigl(d(\ell_\xi(t),\ell_\eta(t))/2\bigr).
\end{equation}
Replacing $b$ by $b+c$ replaces $\ell_\xi(t)$ by $\ell_\xi(t-c)$.
A change of variable in the limit therefore multiplies the right
hand side by $e^{-c}$ as well. We may assume $b(o)=0$.

Let $a_\xi=(\xi|\omega)_o$ and let $\gamma_\xi$ be the unit ray
from $o$ toward $\xi$. Since $(\xi|\omega)_{\ell_\xi(t)}=0$,
the change of basepoint formula gives
\[
 \beta_\xi(\ell_\xi(t))=-t-2a_\xi
                     =\beta_\xi(\gamma_\xi(t+2a_\xi))
 \qquad(t\ge0).
\]
In particular $\ell_\xi(0)$ and $\gamma_\xi(2a_\xi)$ are on the
same horosphere centered at $\xi$. Apply \eqref{eq:flowfinite} at
this pole for time $t$ to both points. If their initial distance is
$D_\xi$, we obtain
\[
 \sinh\bigl(d(\ell_\xi(t),\gamma_\xi(t+2a_\xi))/2\bigr)
 \le e^{-t}\sinh(D_\xi/2).
\]
Thus replacing either point on a pole line by the corresponding
point on the shifted ray introduces an error tending to zero.

For $\xi\ne\eta$ the Gromov product along the two shifted rays gives
\[
 \tfrac12d(\ell_\xi(t),\ell_\eta(t))-t
 \longrightarrow a_\xi+a_\eta-(\xi|\eta)_o=\log r_b(\xi,\eta).
\]
Here the two ray parameters may tend to infinity independently,
since the finite Gromov product is nondecreasing in each parameter
and is squeezed between its diagonal values at their minimum and
maximum. Exponentiating and using $2\sinh u=e^u-e^{-u}$ proves
\eqref{eq:paraboliclimit}. On the diagonal both sides vanish.

In $\HH(Z)$, \eqref{eq:sameheight} gives, for every $t$,
\begin{equation}\label{eq:exact-horosphere}
 2e^{-t}\sinh\bigl(d_H((t,z),(t,w))/2\bigr)=d_Z(z,w).
\end{equation}
Thus the exact punctured boundary at the standard pole is isometric to $Z$.

We next prove a version of the Foertsch--Radke characterization
\cite{FR11} (see also \cite[Corollary~3]{F07report}). For a pair
$x,y$ in a metric space $(Z,r)$, by \emph{approximate midpoints}
we mean a sequence $m_n$ such that
\[
 r(x,m_n)\longrightarrow \tfrac12r(x,y),\qquad
 r(y,m_n)\longrightarrow \tfrac12r(x,y).
\]
In a length space, bisect a rectifiable path of length at most
$r(x,y)+1/n$ by arclength. The two distances are bounded above by
half this length and their sum is at least $r(x,y)$, as required.
In the result below we initially assume neither completeness nor
the existence of geodesics for the boundary metric.

\Needspace{7\baselineskip}
\begin{theorem}[Reconstruction from the exact boundary]\label{thm:FR}
Let $X$ be complete $\CAT(-1)$, let $b$ be a Busemann function
at $\omega$ and suppose $Z=\bd X\setminus\{\omega\}\ne\varnothing$.
If every pair in $(Z,r_b)$ admits approximate midpoints, in particular
if $r_b$ is a length metric, then $(Z,r_b)$ is complete $\CAT(0)$.
The map
\[
 F:\HH(Z)\longrightarrow X,\qquad (t,\xi)\longmapsto\ell_\xi(t)
\]
is a height-preserving isometry onto the union $\cG(X)$ of all
geodesic lines in $X$. This union is closed and convex.
In particular, $X$ is strongly visible at $\omega$ if and only
if every point of $X$ lies on some line.
\end{theorem}

\begin{proof}
Write $r=r_b$. If $Z$ is a singleton, there is just one line
joining the two ideal points of $X$, and the assertion follows.
For $x\ne y$ in $Z$ we shall use approximate midpoints twice.
First, their distances to $x,y$ force the ideal triangle with
vertices $x,y,\omega$ to be hyperbolic. This will give an exact
distance formula on the pole lines. We then use that formula to
show that the approximate midpoints themselves converge.

Both steps use the hyperbolic midpoint comparison. If $P$ is the
midpoint of $[A,B]$ and $Q\in X$, then
\[
 2\cosh(d(A,B)/2)\cosh d(P,Q)
 \le \cosh d(A,Q)+\cosh d(B,Q). \tag{M}\label{eq:mid-hyp}
\]
In the model triangle, adding the two cosine laws at the midpoint
cancels the terms containing the cosines of the supplementary
angles. Thus equality holds there, and comparison gives
\eqref{eq:mid-hyp} in $X$.

\emph{Rigidity of the ideal triangle.}
Fix $x\ne y$ in $Z$ and put $D=r(x,y)$. On the line $xy$ choose
$p$ so that
\[
 \rho_p(x,\omega)=\rho_p(y,\omega)=u .
\]
Indeed, in the quotient of these two Bourdon distances the Busemann
terms at $\omega$ cancel. The Busemann functions at $x$ and $y$
have opposite unit slopes along the line, so the quotient varies
exponentially from zero to infinity. Since $\rho_p(x,y)=1$, we have
\[
 D=e^{-b(p)}/u^2 .
\]

For $\xi\in\bd X$ let $\xi_R$ be the point at distance $R>0$ from
$p$ toward $\xi$. Set
\[
 q_R(\xi,\eta)=\frac{\sinh(d(\xi_R,\eta_R)/2)}{\sinh R}
 \ \nearrow\ \rho_p(\xi,\eta).
\]
To see the monotonicity, compare the two rays at radii $R<R'$ in
the triangle with vertices $p,\xi_{R'},\eta_{R'}$. In the model the
quotient at either radius is the sine of half the comparison angle
at $p$. Comparison at the smaller radius therefore gives
$q_R\le q_{R'}$. The limit follows from the Gromov product
\cite[\S2.3]{FS11}.

For $z\in\bd X$, apply \eqref{eq:mid-hyp} with $A=x_R$, $B=y_R$,
$P=p$ and $Q=z_R$. The left-hand side is $2\cosh^2 R$.
Writing $\cosh d=1+2\sinh^2(d/2)$ on the right, subtracting $2$
and dividing by $2\sinh^2 R$ gives
\[
 1\le q_R(x,z)^2+q_R(y,z)^2
 \le \rho_p(x,z)^2+\rho_p(y,z)^2 .
\]
For $z=\omega$ this gives $2u^2\ge1$. By \eqref{eq:Hamenstadt}
at $p$ and $\rho_p\le1$, for $m\in Z$,
\[
 \frac{r(x,m)^2+r(y,m)^2}{D^2}
 =u^2\,\frac{\rho_p(x,m)^2+\rho_p(y,m)^2}{\rho_p(\omega,m)^2}
 \ge u^2\ge\tfrac12.
\]
For approximate midpoints $m=m_n$ of $x,y$ the left-hand side
tends to $1/2$. Hence $u^2=1/2$. Up to this point we have used
only the two distances of each $m_n$ to the endpoints.

Now take $z=\omega$ again. For every $R$ each summand $q_R^2$ is
at most $1/2$, while their sum is at least one. Thus both are
exactly $1/2$ at every finite radius. It follows that
\[
 \cosh d(x_R,\omega_R)=\cosh d(y_R,\omega_R)=\cosh^2 R .
\]
In particular equality holds in \eqref{eq:mid-hyp}. The segment
from $\omega_R$ to the interior point $p$ of $[x_R,y_R]$ has its
full comparison length. The rigidity of triangle comparison now
gives an isometric embedding of the filled model triangle with the
three prescribed vertices (cf.\ \cite[Proposition~II.2.9 and
Exercise~II.2.10(1)--(2)]{BH99}).

For clarity, we give the argument for this equality case. Write
$A=x_R$, $B=y_R$, $C=\omega_R$ and use bars for comparison points.
Along $[A,B]$ the function $\cosh d(C,\cdot)$ is bounded above by
its model counterpart, with equality at $p$. In fact equality
holds throughout $[A,B]$. Otherwise take a point of strict inequality
and the endpoint on the other side of $p$. Comparison on this
shorter segment gives strict inequality at $p$, since in the model
the value at any interior point is a positive linear combination of
the two endpoint values, with coefficients depending only on the
position and length of the segment. These are the hyperbolic sine
coefficients in \eqref{eq:ebconvex}, as follows from the cosine law.

Map the model triangle into $X$ along the segments from $\bar C$
to $\bar V\in[\bar A,\bar B]$, preserving arclength on each.
For $V,W\in[A,B]$ the triangle $CVW$ has the prescribed model side
lengths by what we just proved. Comparison in these triangles makes
the map distance nonincreasing. For $U\in[C,V]$ with $V$ interior
to $[A,B]$, the function $\cosh d(U,\cdot)$ on the base agrees with
its model value at $V$. The same strict inequality argument gives
agreement on the whole base, and continuity includes $V=A,B$.
In particular all distances from $B$ to $[A,C]$ are exact. Repeating
the argument with $[A,C]$ as base gives equality also between $[A,C]$
and $[B,C]$, since the two maps agree on the sides by uniqueness of
segments. Thus all boundary distances are preserved. Every pair of
points lies on a chord with endpoints on the boundary. Since the map
is distance nonincreasing and preserves the distance of the endpoints,
it is isometric on the chord.

Use the Klein disk and put the model point corresponding to $p$ at
its center. By symmetry the median is perpendicular to the base.
The vertices can therefore be placed at
\[
 (-\tanh R,0),\qquad(\tanh R,0),\qquad(0,\tanh R).
\]
Geodesic segments in this model are straight, so the triangles are
nested. For $R<R'$ the two embeddings agree along the three radial
segments of length $R$, by uniqueness of the segments from $p$ to
$x_{R'},y_{R'},\omega_{R'}$. They consequently agree on the smaller
triangle, by joining its third vertex to each point of its base.
The closure of the union relative to the open disk is the ideal
triangle together with its three sides. Completeness of $X$ extends the isometry to these sides.
The radial rays have the prescribed ends, and asymptotic rays in
the model remain asymptotic in $X$. Thus the sides issuing from
$\omega$ are the given pole lines.

\emph{Distances and completeness.}
In the upper half-plane put $\omega=\infty$ and write $Y$ for
the vertical coordinate. Computing $b$ along the ray from $p$ to
$\omega$ shows that its restriction to the triangle is $-\log Y$
up to a constant. A dilation arranges $Y(p)=e^{-b(p)}$ and removes
this constant. The vertical ray at $p$ is perpendicular to $xy$,
so $p$ is the top of the semicircle with endpoints $x,y$. Its
diameter is $2e^{-b(p)}=D$ by our computation of $u$. Hence the
horizontal separation of the two vertical sides is precisely $r(x,y)$.
The upper half-plane formula gives
\[
 \cosh d(\ell_x(s),\ell_y(t))
 =\cosh(s-t)+\tfrac12 e^{s+t} r(x,y)^2 . \tag{H}\label{eq:line-hyp}
\]
The same identity holds for $x=y$ by the parametrization of the line.

We next prove completeness of $Z$. At equal heights
\eqref{eq:line-hyp} gives
\[
 d(\ell_x(t),\ell_y(t))
 =2\operatorname{arsinh}\bigl(e^t r(x,y)/2\bigr)\le e^t r(x,y).
\]
For an $r$-Cauchy sequence $(x_n)$ the lines $\ell_{x_n}$ are
therefore uniformly Cauchy on every bounded parameter interval.
Completeness of $X$ gives a locally uniform limit $L$ satisfying
$d(L(s),L(t))=|s-t|$ and $b(L(t))=t$. Its negative end is $\omega$,
since
\[
 d(L(t),\ell_{x_1}(t))\le e^t\sup_n r(x_n,x_1)\longrightarrow0
 \qquad(t\to-\infty).
\]
Writing $x$ for its positive end, uniqueness gives $L=\ell_x$.
Using \eqref{eq:line-hyp} at height zero in the reverse direction
now gives $r(x_n,x)\to0$.

\emph{Midpoints at a fixed height.}
Return to the fixed pair $x,y$. Let $P$ be the midpoint of
$[\ell_x(0),\ell_y(0)]$ and put
\[
 K=\cosh\bigl(d(\ell_x(0),\ell_y(0))/2\bigr)=\sqrt{1+D^2/4},
 \qquad s=-\log K.
\]

For $z\in Z$ put
\[
 E(z)=\tfrac12\bigl(r(z,x)^2+r(z,y)^2\bigr)-D^2/4 .
\]
The triangle inequality gives $E(z)\ge0$, and $E(m_n)\to0$ for
approximate midpoints. To determine at which height to evaluate
$\ell_{m_n}$, apply \eqref{eq:mid-hyp} with $Q=\ell_z(v)$ at an
arbitrary height $v$. Substituting \eqref{eq:line-hyp} gives
\[
\begin{aligned}
 2K\cosh d(P,\ell_z(v))
 &\le 2\cosh v+\tfrac12 e^v\bigl(r(z,x)^2+r(z,y)^2\bigr)\\
 &=e^{-v}+\bigl(K^2+E(z)\bigr)e^v.
\end{aligned}
\]
Dividing by $2K$ and using $e^s=1/K$ we obtain
\[
 \cosh d(P,\ell_z(v))\le \cosh(v-s)+\tfrac12e^{v+s}E(z).
\]
For approximate midpoints the bound tends to $\cosh(v-s)$,
which equals one precisely at $v=s$. At this common height we get
\[
 \cosh d(P,\ell_z(s))\le 1+\frac{E(z)}{2K^2}. \tag{F}\label{eq:fixed-hyp}
\]
In particular $\ell_{m_n}(s)\to P$. Applying \eqref{eq:line-hyp}
at this fixed height gives
\[
 r(m_i,m_j)=2K\sinh\bigl(d(\ell_{m_i}(s),\ell_{m_j}(s))/2\bigr)\to0 .
\]
By completeness of $Z$ the sequence has a limit $m$. Passing to
the limit in the two boundary distances shows that $m$ is a
midpoint of $x,y$, and \eqref{eq:line-hyp} gives $\ell_m(s)=P$.
We may now use this identity in \eqref{eq:fixed-hyp} for arbitrary
$z$. Its left-hand side is $1+r(z,m)^2/(2K^2)$ by
\eqref{eq:line-hyp}, whence
\[
 r(z,m)^2\le
 \tfrac12 r(z,x)^2+\tfrac12 r(z,y)^2-\tfrac14 r(x,y)^2 .
\]
In particular the midpoint is unique. Repeated bisection gives an
isometric parametrization at the points $jD/2^n$ of $[0,D]$, since
the sum of the successive distances is $D$. Completeness extends
it to the whole interval. The displayed inequality is exactly the
$\CAT(0)$ midpoint criterion.

\emph{The image.}
We now know that $Z$ is complete $\CAT(0)$. Comparing
\eqref{eq:line-hyp} with Lemma~\ref{lem:H-distance} shows that $F$
is a height-preserving isometry onto its image. This image is
complete, hence closed, and geodesic, hence convex by uniqueness of
segments in $X$. It contains all pole lines and thus has the full
ideal boundary of $X$. As a complete $\CAT(-1)$ space it contains
a line joining each pair of distinct ideal points. By uniqueness in
$X$ these are all the lines of $X$. Conversely every image point
lies on a pole line. Thus the image is $\cG(X)$, and $\cG(X)=X$
is equivalent to strong visibility at $\omega$.
\end{proof}

\begin{definition}[A/B spaces]\label{def:AB}
A marked complete $\CAT(-1)$ space is of \emph{A/B type} if it is
height-preservingly isometric to $\HH(Z)$ for some complete
$\CAT(0)$ space $Z$. By Theorem~\ref{thm:FR} this is equivalent to
strong visibility at its marked pole together with the length property
of its exact \HM{} metric.
\end{definition}

\subsection{A permanence theorem}\label{sec:permanence}
The warping function for a Busemann product with an exponential
extension will be $e^{b_Y}$. The following comparison supplies the
convexity condition in the curvature theorem for warped products.

\begin{lemma}[Busemann convexity]\label{lem:ebconvex}
If $b$ is a Busemann function on a complete $\CAT(-1)$ space and
$\sigma:[0,L]\to X$ a unit-speed segment with $L>0$, then
\begin{equation}\label{eq:ebconvex}
 e^{b(\sigma(s))}\le
 \frac{\sinh(L-s)}{\sinh L}e^{b(\sigma(0))}
 +\frac{\sinh s}{\sinh L}e^{b(\sigma(L))}.
\end{equation}
Thus $e^b$ is sinusoidally $(-1)$-convex in the sense of Alexander--Bishop.
\end{lemma}
\begin{proof}
First fix a finite third vertex $z$. In the comparison triangle
the hyperbolic cosine of the distance from this vertex to the point
at parameter $s$ on the opposite side is a linear combination of
$\cosh s$ and $\sinh s$, by the cosine law. Expressing the two
coefficients in terms of the endpoint values and using comparison
in $X$ gives
\[
 \cosh d(z,\sigma(s))\le
 \frac{\sinh(L-s)}{\sinh L}\cosh d(z,\sigma(0))
 +\frac{\sinh s}{\sinh L}\cosh d(z,\sigma(L)).
\]
Now take $z=c(T)$ on the ray defining $b$ with additive constant
$c_0$. For each fixed $x\in X$,
\[
 d(c(T),x)=T+b(x)-c_0+o(1),\qquad
 \frac{\cosh d(c(T),x)}{\cosh T}\longrightarrow e^{b(x)-c_0}.
\]
Divide the comparison inequality by $\cosh T$ and let $T$ tend to
infinity. The common factor $e^{-c_0}$ cancels, proving
\eqref{eq:ebconvex}.
\end{proof}

\Needspace{7\baselineskip}
\begin{theorem}[Permanence of the curvature bound]\label{thm:ABpermanence}
For every complete $\CAT(0)$ space $F$ and Busemann-marked complete
$\CAT(-1)$ space $(Y,\omega_Y,b_Y)$ there is an isometry
\begin{equation}\label{eq:ABpermanence}
 \HH(F)\bx Y\cong Y\times_{e^{b_Y}}F .
\end{equation}
This space is complete $\CAT(-1)$.
\end{theorem}
\begin{proof}
The common height determines the first coordinate in $\HH(F)$.
Consequently the map from right to left given by
\[
 (y,z)\longmapsto ((b_Y(y),z),y)
\]
is a bijection. We first compare the classes of curves. Along an
absolutely continuous curve $y$ on a compact interval the function
$h=b_Y\circ y$ is absolutely continuous and bounded. For $|h|,|k|\le M$
and $D=d_H((h,z),(k,w))$ we have
\[
 |h-k|\le D,\qquad d_F(z,w)\le 2e^M\sinh(D/2),\qquad
 D\le |h-k|+e^M d_F(z,w).
\]
The middle estimate follows from \eqref{eq:H-cosh}, and the last
one follows by moving first vertically and then at constant height.
These estimates give local bilipschitz equivalence with uniform
constants on bounded height ranges. Hence absolute continuity in
$\HH(F)$ is equivalent to coordinatewise absolute continuity there.
The positive warping function $e^{b_Y}$ is bounded above and away
from zero on the same height ranges, so the warped length on the
right is computed on the same coordinate curves.

At a common point of differentiability, subtract $1$ from both
sides of \eqref{eq:H-cosh} for a time increment $\delta$ and divide
by $\delta^2/2$. Passing to the limit gives squared speed
$|h'|^2+e^{2h}|\dot z|^2$ in $\HH(F)$.
Thus with $h=b_Y\circ y$ the squared product integrand is
\[
 |h'|^2+e^{2h}|\dot z|^2+|\dot y|^2-|h'|^2
 =|\dot y|^2+e^{2b_Y(y)}|\dot z|^2.
\]
The square root of this expression is the warped product integrand
on exactly the same coordinate curves, proving \eqref{eq:ABpermanence}.

Completeness follows from Theorem~\ref{thm:complete}. For $F$ a point
the space is $Y$. Otherwise use \cite[Theorem~2.2]{AB16}. The base
is $\CAT(-1)$ and $f=e^{b_Y}$ is positive, Lipschitz on bounded sets
and sinusoidally $(-1)$-convex by Lemma~\ref{lem:ebconvex}.
Along a pole ray $f$ tends to zero, so the required fiber bound is
$-(\inf f)^2=0$.
\end{proof}

\begin{corollary}[Boundary product]\label{cor:ABidentities}
For complete $\CAT(0)$ spaces $Z,W$,
\begin{equation}\label{eq:H-product}
 \HH(Z)\bx\HH(W)\cong\HH(Z\lp W).
\end{equation}
The corresponding exact \HM{} metric satisfies
\begin{equation}\label{eq:boundarypyth}
 r_*((z,w),(z',w'))^2=d_Z(z,z')^2+d_W(w,w')^2 .
\end{equation}
In particular \eqref{eq:hyper-dimension} holds, and
$\mathbb H^n\bx Y\cong Y\times_{e^{b_Y}}\R^{n-1}$ is $\CAT(-1)$
for every Busemann-marked complete $\CAT(-1)$ space $Y$.
\end{corollary}
\begin{proof}
Apply \eqref{eq:ABpermanence} with $Y=\HH(W)$ and $F=Z$. Under
the correspondence $((h,z),(h,w))\mapsto(h,(z,w))$ the squared
integrand becomes
\[
 |h'|^2+e^{2h}|\dot w|^2+e^{2h}|\dot z|^2
 =|h'|^2+e^{2h}|(\dot z,\dot w)|_2^2 ,
\]
where the last speed is that of the curve in $Z\lp W$. This proves
\eqref{eq:H-product} with the specified height. The synchronized
verticals are precisely the verticals over $(z,w)$, so
\eqref{eq:exact-horosphere} recovers the distance of $Z\lp W$ with
its given normalization. This is \eqref{eq:boundarypyth}. The
hyperbolic cases follow from $\HH(\R^{n-1})\cong\mathbb H^n$.
\end{proof}

The trees in Section~\ref{sec:trees} show that \eqref{eq:boundarypyth}
can fail for general Busemann products.

\Needspace{9\baselineskip}

\section{Trees and nonuniqueness}\label{sec:trees}
A tree factor allows a direct curvature proof by gluing horoballs.
For two trees the exact boundary metric is a maximum product. We use
this to construct two inequivalent marked decompositions of a proper tree.

\subsection{A real tree as one factor}\label{subsec:treefactor}
\begin{proposition}[A tree factor]\label{prop:treefactor}
Let $T$ be a complete real tree and $Y$ a complete $\CAT(-1)$ space,
both marked by Busemann functions. Then $S=T\bx Y$ is complete
$\CAT(-1)$ with the common height as a Busemann function.
For $p=(x,y),q=(x',y')\in S$, let $m=x\wedge x'$ be the first
common point of the two rays in $T$ toward the selected end and
put $c=b_T(m)$. Then
\[
 d_*(p,q)=\min_{b_Y(z)=c}\bigl(d_Y(y,z)+d_Y(z,y')\bigr).
\]
\end{proposition}
\begin{proof}
Completeness and the assertion about the marking follow from
Theorem~\ref{thm:complete} and Proposition~\ref{prop:finite}.
The main point is to identify the metric on the part of the product
lying over finitely many rays of $T$. Throughout the proof $S_A$
denotes the subset of $S$ lying over $A\subseteq T$, equipped with
the restriction of $d_*$.

\emph{One ray.}
For $u\in T$ write $R_u$ for the ray toward the selected end,
parametrized by height on $(-\infty,b_T(u)]$. The map
\[
 B_u=\{w\in Y:b_Y(w)\le b_T(u)\}\longrightarrow S_{R_u},
 \qquad w\longmapsto (R_u(b_Y(w)),w)
\]
is bijective. For two points of its image the tree distance is the
absolute difference of the heights. Its square therefore cancels
the correction term in \eqref{eq:rho}. Both bounds in
$d_Y\le d_*\le\rho$ give exactly the distance in $Y$. Thus $S_{R_u}$
is isometric to a closed convex horoball of $Y$ and in particular
is complete $\CAT(-1)$.

\emph{Passage through the merging point.}
Every continuous path in $T$ from $x$ to $x'$ contains $[x,x']$,
hence passes through $m=x\wedge x'$. An admissible path in $S$
from $p$ to $q$ must therefore pass through a point $(m,z)$ with
$b_Y(z)=c$. Such points exist since $c\le b_Y(y)$ and the pole ray
from $y$ reaches that level. Splitting the path at any such passage
and projecting to $Y$ gives the lower bound in
\[
 d_*(p,q)=\inf_{b_Y(z)=c}\bigl(d_Y(y,z)+d_Y(z,y')\bigr).
\]
Conversely, for any $z$ at that level, the pairs $p,(m,z)$ and
$(m,z),q$ lie over $R_x$ and $R_{x'}$, respectively. The one-ray
isometries give the reverse bound by the triangle inequality.
At this stage we have taken an infimum only.

\emph{Finite unions of rays.}
Suppose that $A$ is a nonempty finite union of pole rays and that
$S_A$ is $\CAT(-1)$. Add one more pole ray $R$. Each old ray meets
$R$ in a terminal subray of $R$. These subrays are nested and
there are only finitely many, so their union $A\cap R$ is a ray
$R_v$. The intersection $S_{R_v}$ is a complete horoball in the
one-ray description. It is convex in both pieces, since its own
segments are segments in each of the uniquely geodesic pieces.

We must check that identifying the two copies of $S_{R_v}$ gives
precisely the restricted metric on $S_{A\cup R}$. For points in
the same piece this is already the case. If $x\in A$ and $x'\in R$,
both $R_x\subseteq A$ and $R_{x'}\subseteq R$ contain $m$, so
$m\in R_v$. It follows that
\[
\begin{aligned}
 d_*(p,q)
 &\le \inf_{w\in S_{R_v}}\bigl(d_*(p,w)+d_*(w,q)\bigr)\\
 &\le \inf_{b_Y(z)=c}\bigl(d_Y(y,z)+d_Y(z,y')\bigr)
 =d_*(p,q).
\end{aligned}
\]
The second inequality uses just the points $w=(m,z)$ in the
intersection. The middle expression in the first line is the
distance in the gluing. The gluing theorem
\cite[Theorem~II.11.1]{BH99} now proves the induction step.
Each finite union is complete as a finite union of complete
subspaces.

\emph{The full product.}
Every finite set of points in $S$ lies in one of these isometrically
embedded $\CAT(-1)$ spaces, by taking the pole rays of its tree
coordinates. In particular any two points are joined by a segment.
Given a geodesic triangle in $S$ and two points on its sides, take
a finite union containing the three vertices and the two points.
The distance equalities characterizing the positions of the side
points still hold in this subspace. Hence they lie on the corresponding
segments there, at the same parameters. Triangle comparison in the
subspace gives exactly the required inequality in $S$.

Finally a segment from $p$ to $q$ meets the fiber over $m$ at some
$(m,z)$. Its two subsegments have lengths $d_Y(y,z)$ and $d_Y(z,y')$
by the one-ray isometries. Their sum is $d_*(p,q)$, which proves
attainment of the infimum.
\end{proof}

Uniqueness of the segment in $S$ does not imply uniqueness of
the minimizer $z$. If $[y,y']$ meets the horosphere $b_Y=c$, the
minimum is $d_Y(y,y')$. Equality in the triangle inequality shows
that the intersection of the segment with that horosphere is
precisely the set of minimizers. For instance, take two infinite tripods marked at
their downward ends, branching at heights $0$ in $T$ and $-1$ in $Y$.
In each tree choose the two points at height $1$ on distinct upward
branches. Then $c=0$ and $[y,y']$ meets this level twice. The unique
product geodesic passes through both lifted points.

\begin{proposition}[Two trees]\label{prop:twotrees}
For complete Busemann-marked real trees $T_1,T_2$ the product
$S=T_1\bx T_2$ is a complete real tree with
\begin{equation}\label{eq:treemax}
 d_*(p,q)=\max_{i=1,2}d_{T_i}(p_i,q_i).
\end{equation}
\end{proposition}
\begin{proof}
Write $h,k$ for the common endpoint heights. In factor $i$ the
rays from $p_i,q_i$ toward the selected end first merge at height
\[
 m_i=\tfrac12\bigl(h+k-d_{T_i}(p_i,q_i)\bigr),
\]
since the segment between these points consists of the two initial
parts of their rays. The synchronized rays agree at a given height
if and only if both pairs of coordinate rays agree there. They
therefore first merge at height $m=\min\{m_1,m_2\}$. Following the
two rays to their first common point and back gives a path of length
\[
 h+k-2m=\max_i d_{T_i}(p_i,q_i).
\]
Indeed on each directed part both factor speeds and the absolute
height speed agree, so \eqref{eq:action} counts this speed once.
The reverse inequality follows by projection. This proves
\eqref{eq:treemax}, and the path just constructed is the unique
segment by Proposition~\ref{prop:treefactor}.

For three points $p,q,r$, denote the pairwise merging heights by
$m_{pq},m_{pr},m_{qr}$. At any height at which the rays of $p$ and
$q$ as well as those of $p$ and $r$ agree, the rays of $q$ and $r$
also agree. Thus $m_{qr}\ge\min\{m_{pq},m_{pr}\}$, and similarly
for the other two pairs. The smallest height occurs at least twice.
If $m_{pq}=m_{pr}\le m_{qr}$, the first common point $c$ of the
rays from $q,r$ lies on both $[p,q]$ and $[p,r]$. The parts of
these segments from $p$ to $c$ coincide, and the remaining parts
are the two pieces of $[q,r]$ on either side of $c$. Thus the
triangle is a possibly degenerate tripod, and $S$ is a real tree.
\end{proof}

Let $\omega$ be the common end of the synchronized downward rays and
put $E_i=\bd T_i\setminus\{\omega_i\}$. We identify the punctured
boundary of $S$ with $E_1\times E_2$. For this identification we
need only the lines joining pairs of distinct ends. There is no
visibility assumption on the trees.

In fact a line $L$ in $S$ from $\omega$ to another end, parametrized
by height, projects to lines $L_i$ since
\[
 |s-t|\le d_{T_i}(L_i(s),L_i(t))\le |s-t| .
\]
Their negative halves follow the selected rays. Conversely any two
pole lines in the factors synchronize to a pole line by
\eqref{eq:treemax}. Uniqueness of the line joining two distinct
ends in a tree makes the constructions inverse. This includes the
case when some $E_i$ is empty. Now $s\mapsto 2e^{-t}\sinh(s/2)$
is increasing, so it commutes with the maximum in \eqref{eq:treemax}.
Taking the limit in \eqref{eq:paraboliclimit} gives
\begin{equation}\label{eq:treerand}
 r_*((\xi_1,\xi_2),(\eta_1,\eta_2))
 =\max\{r_1(\xi_1,\eta_1),r_2(\xi_2,\eta_2)\}.
\end{equation}

\subsection{A nonuniqueness example}\label{subsec:treeexample}
Here a marked factorization is a height-preserving isometry onto a
Busemann product of marked complete $\CAT(-1)$ spaces. A space other
than the marked line is marked-irreducible if every such binary
factorization has a marked line factor.

\begin{definition}[Finite ultrametrics]\label{def:finiteE}
For positive integers $a_1,\ldots,a_k$ let $E(a_1,\ldots,a_k)$
consist of $k$ clusters of these sizes, with distance $1$ between
distinct points of one cluster and $2$ between clusters.
\end{definition}

We recall how to realize any nonempty finite ultrametric space
$E$ as an exact punctured boundary. On $E\times\R$ identify
\[
 (\xi,h)\sim(\eta,k)
 \quad\Longleftrightarrow\quad h=k\ \text{ and }\ d_E(\xi,\eta)\le e^{-h}.
\]
At each height this is an equivalence relation by the ultrametric
inequality, and the partitions become coarser as height decreases.
Write $T(E)$ for the quotient. Its vertical lines merge along
downward rays. More explicitly, adding one vertical at a time
attaches it along the longest of its finitely many common downward
rays with the preceding verticals. This gives a real tree with
common downward end $\omega$. The path from $[\xi,h]$ to $[\eta,k]$
descends to their first common ancestor and ascends to the second
point. Its length is
\begin{equation}\label{eq:treequot}
 d_T([\xi,h],[\eta,k])
 =h+k-2\min\{h,k,-\log d_E(\xi,\eta)\},
 \qquad -\log 0=+\infty .
\end{equation}
The minimum is the height of the first common ancestor. Taking
$[\eta,k]=[\eta,-T]$ and letting $T\to\infty$ shows that the
Busemann function is $h$ with the indicated normalization.
The tree is proper, since each bounded set lies in a finite union
of bounded vertical segments. Every segment extends at both ends,
as there are no terminal vertices and only finitely many branching
levels. The ends are precisely $E\cup\{\omega\}$.

For $\xi\ne\eta$ and $t>-\log d_E(\xi,\eta)$ the distance at level
$t$ is $2t+2\log d_E(\xi,\eta)$. Consequently
\[
 2e^{-t}\sinh\bigl(d_T([\xi,t],[\eta,t])/2\bigr)
 =d_E(\xi,\eta)-\frac{e^{-2t}}{d_E(\xi,\eta)}
 \longrightarrow d_E(\xi,\eta).
\]
For coincident endpoints both distances vanish. Hence the exact
metric in \eqref{eq:paraboliclimit} is $d_E$.
Write $T(a_1,\ldots,a_k)=T(E(a_1,\ldots,a_k))$.

For finite nonempty ultrametrics $E,F$ we obtain a marked isometry
\begin{equation}\label{eq:Tprod}
 T(E)\bx T(F)\cong T(E\times_{\max}F).
\end{equation}
Indeed the equivalence relations give a well-defined bijection
$([\xi,h],[\alpha,h])\mapsto[(\xi,\alpha),h]$. Both pairs of verticals
agree at precisely the heights at or below
\[
 \min\{-\log d_E(\xi,\eta),-\log d_F(\alpha,\beta)\}
 =-\log d_{\max}\bigl((\xi,\alpha),(\eta,\beta)\bigr).
\]
Taking the minimum of this number and the two endpoint heights
gives the first merging height on both sides of \eqref{eq:Tprod}.
The distance formulas \eqref{eq:treemax} and \eqref{eq:treequot}
therefore agree.

For the two-level spaces in Definition~\ref{def:finiteE}, the
clusters in a maximum product are the products of the clusters in
the two factors. In particular
\begin{equation}\label{eq:finiteidentity}
 E(1,2,4)\times_{\max}E(1,8)
 \cong E(1,2)\times_{\max}E(1,4,16)
\end{equation}
since both sides have cluster sizes $1,2,4,8,16,32$.

\begin{lemma}[Irreducibility]\label{lem:treeirreduc}
Each of $T(1,2,4)$, $T(1,8)$, $T(1,2)$ and $T(1,4,16)$ is
marked-irreducible.
\end{lemma}
\begin{proof}
We first show that each of the four finite ultrametrics is
irreducible for maximum products. Suppose $E=U\times_{\max}V$.
The two factors embed isometrically as slices, so they are finite
ultrametrics with distances in $\{0,1,2\}$. Write $k(W)$ for the
number of equivalence classes of the relation $d_W<2$. Since
\[
 d_{\max}((u,v),(u',v'))<2
 \quad\Longleftrightarrow\quad
 d_U(u,u')<2\ \text{ and }\ d_V(v,v')<2,
\]
we have $k(E)=k(U)k(V)$. In each case $k(E)$ is prime, either two
or three. Thus one factor, say $V$, has a single class. Every
cluster of $E$ is then of the form $C\times V$ and has cardinality
divisible by $|V|$. The singleton cluster forces $|V|=1$.

Now let $T(E)\cong X\bx Y$ be a marked factorization into complete
$\CAT(-1)$ spaces. We have to show that this gives a maximum product
on the boundary even though the factors were arbitrary. Every point
of $T(E)$ lies on a pole line. By Lemma~\ref{lem:sections} below,
whose proof uses only Section~\ref{sec:metric}, both factors are
strongly visible at their poles and admit isometric coordinate
sections into $T(E)$. As geodesic subspaces of a real tree they
are themselves real trees.

Put $E_X=\bd X\setminus\{\omega_X\}$ and
$E_Y=\bd Y\setminus\{\omega_Y\}$. The boundary identification
\eqref{eq:treerand} now gives
\[
 (E,d_E)\iso (E_X,r_{b_X})\times_{\max}(E_Y,r_{b_Y}).
\]
By the first part of the proof one of these factors is a singleton,
say $E_Y=\{\eta\}$. The only ends of $Y$ are $\omega_Y$ and $\eta$.
Strong visibility puts every point of $Y$ on the unique line
joining these ends. Thus $Y$ is the marked line, the unit of the
Busemann product.
\end{proof}

\Needspace{7\baselineskip}
\begin{theorem}[Nonunique decomposition]\label{thm:treecounter}
There exists a proper, geodesically complete real tree with two decompositions
\begin{equation}\label{eq:treecounter}
 T(1,2,4)\bx T(1,8)\cong T(1,2)\bx T(1,4,16)
\end{equation}
into marked-irreducible $\CAT(-1)$ factors of different isometry types.
\end{theorem}
\begin{proof}
Apply \eqref{eq:Tprod}, \eqref{eq:finiteidentity} and
Lemma~\ref{lem:treeirreduc}. The factors on the left have $8$ and
$10$ ends and those on the right $4$ and $22$. No permutation
therefore pairs the factors even as unmarked spaces. The common tree
has $64$ ends.
\end{proof}

\Needspace{9\baselineskip}

\section{De Rham decomposition of A/B spaces}\label{sec:derham}
Suppose that an A/B space is given as a marked Busemann product.
A priori the factors are only assumed to be complete $\CAT(-1)$
spaces. We shall recognize each of them as an exponential extension
by constructing a retraction of the original space onto a copy of
that factor. Restricting the retraction to height zero will give a
retraction of the base with closed convex image.

This construction also identifies the exact boundary coordinates of
the given factorization. We can then apply the metric de Rham theorems
to the base, first under a finite affine-rank hypothesis and then,
for proper spaces, without a dimension bound.

\subsection{Coordinate sections}\label{subsec:sections}
\begin{definition}[Marked factorization]\label{def:marked}
A finite marked Busemann factorization of $(S,\omega,h)$ is a
height-preserving isometry onto the synchronized product of finitely
many Busemann-marked complete $\CAT(-1)$ spaces $(X_i,\omega_i,b_i)$
with integrand \eqref{eq:speed}, carrying $\omega$ to the common negative end.
A marked space other than the marked line is \emph{marked-irreducible}
if every such binary factorization has a marked line factor.
\end{definition}

Identify $S$ with the product via the given isometry and write
$\pi_i$ for its coordinate projections. We call a map short if it
is $1$-Lipschitz. A pole line is parametrized by height, with the
selected pole at its negative end.

\begin{lemma}[Coordinate sections]\label{lem:sections}
Let $S=X_1\bx\cdots\bx X_m$ be a finite marked factorization
of a complete $\CAT(-1)$ space containing a pole line. The projections
are short and take pole lines to pole lines. For any choice of
pole lines $L_j$ in the other factors the section
\begin{equation}\label{eq:section}
 \pi_i j_i(x)=x,\qquad \pi_j j_i(x)=L_j(b_i(x))\quad(j\ne i)
\end{equation}
is a height-preserving isometric embedding $j_i:X_i\to S$.
If $S$ is strongly visible at its pole, so is each factor at its pole.
\end{lemma}
\begin{proof}
The inequality $d_\infty\le d_*$ in \eqref{eq:bounds} says precisely
that every $\pi_i$ is short. Let $L$ be a pole line in $S$ and write
$L_i=\pi_i\circ L$. Since $b_i(L_i(t))=h(L(t))=t$, shortness of
$b_i$ and of $\pi_i$ gives
\[
 |s-t|\le d_i(L_i(s),L_i(t))\le d_S(L(s),L(t))=|s-t|.
\]
Thus $L_i$ is a complete unit-speed line. To identify its negative
end, apply \eqref{eq:flowfinite} to $L_i(t-a)$ and $L_i(t)$, with
flow times $0$ and $a\ge0$. The height difference is $-a$ and
the distance is $a$, so that
\[
 \cosh d_i\bigl(L_i(t-a),\phi_a^i L_i(t)\bigr)\le 1.
\]
It follows that $L_i(t-a)=\phi_a^i L_i(t)$, as required.

In particular, a single pole line in $S$ supplies pole lines in all
the factors. Fix $i$ and choose any such lines $L_j$ for $j\ne i$.
They are defined at every height, so \eqref{eq:section} defines a
section on all of $X_i$, with $h\circ j_i=b_i$. For $x,y\in X_i$
write $\Delta=b_i(x)-b_i(y)$. The distance in each of the other
coordinates is $|\Delta|$. Hence
\[
 \rho(j_i x,j_i y)^2
 =d_i(x,y)^2+(m-1)\Delta^2-(m-1)\Delta^2=d_i(x,y)^2.
\]
Applying \eqref{eq:bounds} once more gives
\[
 d_i(x,y)\le d_S(j_i x,j_i y)\le\rho(j_i x,j_i y)=d_i(x,y).
\]
Finally, if $S$ is strongly visible at its pole, take any $x\in X_i$
and a pole line through $j_i x$. Its projection is a pole line through
$x$, which proves strong visibility in the factor.
\end{proof}

\subsection{Direct recognition of the factors}\label{subsec:recognition}
We first describe the short self-maps that arise by composing a
projection with a section. The distance formula for an exponential
extension allows us to recover such a map from its restriction to
a single horosphere.

\begin{lemma}[Height-preserving maps and retracts]\label{lem:base}
For complete $\CAT(0)$ spaces $Z,W$, the short height-preserving
maps $P:\HH(Z)\to\HH(W)$ are exactly the maps
\begin{equation}\label{eq:vertical}
 P(t,z)=(t,Rz)\qquad\text{with }R:Z\to W\text{ short}.
\end{equation}
Surjective isometries correspond to surjective isometries, and for $Z=W$ retractions
correspond to retractions. The image of any short retraction of $Z$
is closed and convex.
\end{lemma}
\begin{proof}
Write $P(t,z)=(t,R_t z)$. For fixed $z$ the points $(s,z)$ and
$(t,z)$ have distance $|s-t|$. Their images have distance at most
$|s-t|$ by shortness and at least $|s-t|$ by their heights. Applying
\eqref{eq:H-cosh} to the images gives
\[
 \cosh(s-t)=\cosh(s-t)+\tfrac12 e^{s+t}d_W(R_s z,R_t z)^2.
\]
Thus $R_t z$ is independent of $t$. Denote its value by $Rz$.
On the horosphere of height zero, shortness now reads
\[
 2\operatorname{arsinh}\bigl(d_W(Rz,Rw)/2\bigr)
 \le 2\operatorname{arsinh}\bigl(d_Z(z,w)/2\bigr)
\]
by \eqref{eq:sameheight}. Strict monotonicity gives shortness of $R$.
Conversely, if $R$ is short, \eqref{eq:H-cosh} shows that the map
in \eqref{eq:vertical} is short for arbitrary pairs of heights.
The same argument with equality characterizes distance-preserving
maps, and surjectivity is equivalent for the two maps.

When $Z=W$, equation \eqref{eq:vertical} gives $P^2=P$ if and only
if $R^2=R$. In this case $C=R(Z)$ is the fixed point set of $R$
and is closed by continuity. Let $x,y\in C$ and $z\in[x,y]$. Then
\[
 d_Z(x,y)\le d_Z(x,Rz)+d_Z(Rz,y)
 \le d_Z(x,z)+d_Z(z,y)=d_Z(x,y).
\]
Both of the individual distance bounds are therefore equalities.
By uniqueness of segments, $Rz$ is the point of $[x,y]$ at distance
$d_Z(x,z)$ from $x$, that is, $Rz=z$. Thus $C$ is convex.
\end{proof}

Now let $Z$ be complete $\CAT(0)$ and fix a finite marked factorization
of $S=\HH(Z)$. Denote the exact punctured boundaries of its factors by
\[
 (E_i,r_i)=(\bd X_i\setminus\{\omega_i\},r_{b_i}).
\]
For $z\in Z$ the vertical line $V_z(t)=(t,z)$ projects to a pole
line in each $X_i$ by Lemma~\ref{lem:sections}. Its positive endpoint
defines the $i$th boundary coordinate
\begin{equation}\label{eq:endpoints}
 p_i(z)=(\pi_i\circ V_z)(+\infty)\in E_i .
\end{equation}
At this stage no length property of the factor metrics $r_i$ is assumed.

\Needspace{7\baselineskip}
\begin{theorem}[Factor recognition and finite decomposition correspondence]
\label{thm:recognition}
Each $(E_i,r_i)$ is complete $\CAT(0)$ and $X_i\iso\HH(E_i)$ by
a height-preserving isometry. The given factorization is the lift of
the isometry
\begin{equation}\label{eq:boundary}
 p=(p_1,\ldots,p_m): Z\longrightarrow E_1\lp \cdots\lp E_m.
\end{equation}
In particular,
\begin{equation}\label{eq:squares}
 d_Z(z,w)^2=\sum_{i=1}^m r_i(p_i(z),p_i(w))^2 .
\end{equation}
Conversely, every finite $\ell^2$ decomposition of $Z$ induces a marked
Busemann factorization of $\HH(Z)$. For $Z$ with more than one point,
marked irreducibility of $\HH(Z)$ is equivalent to metric product
irreducibility of $Z$.
\end{theorem}
\begin{proof}
\emph{The factors as exponential extensions.}
Fix $i$ and a section $j_i$ as in Lemma~\ref{lem:sections}. Since
$\pi_i j_i=\id_{X_i}$, the composition $P_i=j_i\pi_i$ is a short
height-preserving retraction of $\HH(Z)$ onto $j_i(X_i)$.
Lemma~\ref{lem:base} gives a short retraction $R_i$ of $Z$ such that
\[
 P_i(t,z)=(t,R_i z),\qquad
 j_i(X_i)=\R\times C_i,\qquad C_i=R_i(Z).
\]
The set $C_i$ is closed and convex in $Z$. It is consequently
complete $\CAT(0)$ with its restricted metric. For $c,d\in C_i$,
the right-hand side of \eqref{eq:H-cosh} is the same whether we
compute the distance between $(s,c)$ and $(t,d)$ in $\HH(C_i)$ or
in $\HH(Z)$. Hence $j_i$ identifies $X_i$ isometrically with
$\HH(C_i)$, preserving the height.

\emph{The normalization of the boundary coordinates.}
By Lemma~\ref{lem:H-boundary}, each $\eta\in E_i$ corresponds under
$j_i$ to the positive end of a unique vertical over a point
$\theta_i(\eta)\in C_i$. This defines a bijection
$\theta_i:E_i\to C_i$. Write $L_i^\eta$ for the pole line with positive
end $\eta$, parametrized by $b_i$. Since $j_i$ preserves height,
$j_i L_i^\eta(t)=(t,\theta_i(\eta))$. In particular, for every $t$,
\[
 2e^{-t}\sinh\bigl(d_i(L_i^\eta(t),L_i^\zeta(t))/2\bigr)
 =d_Z\bigl(\theta_i(\eta),\theta_i(\zeta)\bigr)
\]
by \eqref{eq:exact-horosphere}. Letting $t\to\infty$ and using
\eqref{eq:paraboliclimit} proves that $\theta_i$ is an isometry
for the given metric $r_i$. In particular $E_i$ is complete $\CAT(0)$.

For the lines projected from $S$ we have
\[
 j_i\pi_i V_z(t)=P_i(t,z)=(t,R_i z).
\]
Taking positive endpoints gives $\theta_i p_i(z)=R_i z$.
Composing $j_i$ with $(t,c)\mapsto(t,\theta_i^{-1}c)$ thus gives a
height-preserving isometry $X_i\to\HH(E_i)$ which takes
$\pi_i V_z(t)$ to $(t,p_i(z))$. Although the slice $C_i$ was
constructed using partner lines, the latter formula is independent of
their choice by \eqref{eq:endpoints}. It determines the isometry on
all of $X_i$, since $\pi_i$ has a section.

\emph{The product and its converse.}
For any complete $\CAT(0)$ spaces $Z_1,\ldots,Z_m$, the identification
of a synchronized tuple $((t,z_1),\ldots,(t,z_m))$ with
$(t,(z_1,\ldots,z_m))$ gives a height-preserving isometry
\begin{equation}\label{eq:finiteH}
 \HH(Z_1)\bx\cdots\bx\HH(Z_m)\iso\HH(Z_1\lp\cdots\lp Z_m).
\end{equation}
Indeed, the two-factor assertion is Corollary~\ref{cor:ABidentities},
and Proposition~\ref{prop:finite} permits successive grouping. In
terms of the integrand, the cancellation at each step amounts to
\[
 \sum_{i=1}^m\bigl(|h'|^2+e^{2h}|\dot z_i|^2\bigr)-(m-1)|h'|^2
 =|h'|^2+e^{2h}\sum_{i=1}^m|\dot z_i|^2 .
\]
Applying \eqref{eq:finiteH} with $Z_i=E_i$, the given factorization
becomes the surjective isometry
\[
 \HH(Z)\longrightarrow\HH(E_1\lp\cdots\lp E_m),\qquad
 (t,z)\longmapsto(t,p(z)).
\]
By Lemma~\ref{lem:base}, $p$ itself is a surjective isometry, proving
\eqref{eq:boundary}. The formula for the distance in the target gives
\eqref{eq:squares}.

Conversely, let $Z\iso Z_1\lp\cdots\lp Z_m$ be any finite metric
product decomposition. Fixing all but the $i$th coordinate gives a
copy of $Z_i$ in $Z$. Replacing the other coordinates by their fixed
values defines a short retraction, so this copy is closed and convex
by Lemma~\ref{lem:base}. Thus each $Z_i$ is complete $\CAT(0)$.
Lift the given base isometry by \eqref{eq:vertical} and apply
\eqref{eq:finiteH} in reverse. The projected verticals have precisely
the prescribed base coordinates as their endpoints.

A one-point base gives the marked line, whose punctured boundary
in turn consists of a single point. Thus a binary decomposition with
both bases nontrivial is equivalent to a marked factorization with
neither factor a marked line.
\end{proof}

The slices can now be read off directly from the boundary. Fix
$\eta_j^0\in E_j$ for $j\ne i$ and let $\sigma_i:E_i\to Z$ be given by
\[
 \sigma_i(\eta)=p^{-1}(\eta_1^0,\ldots,\eta_{i-1}^0,
                     \eta,\eta_{i+1}^0,\ldots,\eta_m^0).
\]
Equation \eqref{eq:squares} shows that $p_i$ is short and $\sigma_i$
is isometric. Since $p_i\sigma_i=\id_{E_i}$, the map $\sigma_i p_i$
is a short retraction onto this slice. Its lift over all heights
is $j_i\pi_i$ for the choice of partner lines with positive ends
$\eta_j^0$ in \eqref{eq:section}. In particular, for a fixed
decomposition, slices of different factors through $z$ intersect only
at $z$, and their hyperbolic lifts intersect precisely in $V_z$.

Theorem~\ref{thm:FR} also allows us to apply the correspondence when
only part of the space is covered by geodesic lines.

\Needspace{8\baselineskip}
\begin{corollary}[Restriction to the union of lines]\label{cor:union-lines}
Under the hypotheses of Theorem~\ref{thm:FR}, any finite marked
factorization $X=X_1\bx\cdots\bx X_m$ restricts isometrically to
\[
 \cG(X)=\cG(X_1)\bx\cdots\bx\cG(X_m).
\]
In particular, each $\cG(X_i)$ is of A/B type and the exact
boundary of $X$ splits as the $\ell^2$ product of the exact
boundaries of the $X_i$.
\end{corollary}
\begin{proof}
Let $Y_i$ be the union of the pole lines in $X_i$, and write
$E_i=\bd X_i\setminus\{\omega_i\}$. By
Theorem~\ref{thm:FR}, every point of $\cG(X)$ lies on a pole line,
so its $i$th coordinate belongs to $Y_i$ by Lemma~\ref{lem:sections}.
Conversely, take a synchronized tuple $(x_i)$ with $x_i\in Y_i$ and
choose pole lines $L_i$ through $x_i$, parametrized by height. The
curve $L(t)=(L_i(t))_i$ passes through the given tuple and satisfies
\[
 |s-t|\le d_X(L(s),L(t))\le\rho(L(s),L(t))=|s-t|.
\]
Its negative half follows the simultaneous flow toward the marked
end. Thus $\cG(X)$ agrees as a set with the synchronized product of
the $Y_i$.

Fix a section $j_i$ using pole lines in the other factors. Since an
isometric embedding takes lines to lines, we obtain
\[
 \cG(X_i)\subseteq j_i^{-1}(\cG(X))=Y_i\subseteq\cG(X_i).
\]
Consequently $Y_i=\cG(X_i)$ is closed and convex, since $\cG(X)$
has these properties and $j_i$ takes segments to segments. The
restriction of $b_i$ is a Busemann function on $Y_i$, computed along
the negative half of any of its pole lines with the appropriate
additive constant. Every $\eta\in E_i$ is joined to $\omega_i$ by a
line in $X_i$, necessarily contained in $Y_i$. Thus $Y_i$ has full
ideal boundary, with the same exact metric by \eqref{eq:paraboliclimit}.

It remains to compare the distances on this synchronized set.
Every admissible curve for the restricted product is admissible in
$X$ with the same action. Conversely, the segment in $X$ between two
points of $\cG(X)$ lies in $\cG(X)$ by convexity. Its projections
are Lipschitz curves in the $Y_i$, and \eqref{eq:speed} identifies
its action in the restricted product with its length in $X$.
This proves equality of the two metrics. Apply
Theorem~\ref{thm:recognition} to $\cG(X)\iso\HH(Z)$, with the
restricted markings on the factors.
\end{proof}

\Needspace{6\baselineskip}
\begin{example}[A boundary splitting that does not lift to the whole space]
\label{ex:attached-segment}
Attach a finite segment of positive length at a point $q\in\Hyp^3$.
The resulting space $X$ is proper $\CAT(-1)$ by gluing. A line
cannot enter the added segment, so $\cG(X)=\Hyp^3$. The exact
punctured boundary at any pole is isometric to $\R^2$, as is seen by
computing the metric on the pole lines in $\Hyp^3$.

Nevertheless, $X$ is marked-irreducible. Indeed, outside $\cG(X)$
there is at most one point at each height, since the height of a
point $x$ on the added segment equals $b(q)+d_X(q,x)$. Suppose
$X=X_1\bx X_2$ and take a point outside $\cG(X)$. By Corollary~\ref{cor:union-lines},
after interchanging factors its first coordinate $x_1$ lies outside
$\cG(X_1)$. Pairing $x_1$ with any point of $\cG(X_2)$ of the same
height still gives a point outside $\cG(X)$. Thus $\cG(X_2)$ has
just one point at that height. Since $\cG(X_2)$ is of A/B type,
its base is a point and it is a marked line.

It follows that $\cG(X_1)\iso\Hyp^3$ by the unit property. In
particular, $\cG(X_1)$ has more than one point at every height.
If $X_2$ contained a point outside $\cG(X_2)$, varying its partner
in $\cG(X_1)$ would now contradict uniqueness off $\cG(X)$ at that
height. Hence $X_2=\cG(X_2)$ is a marked line. The splitting of
$\R^2$ into two lines lifts to $\cG(X)$ but cannot lift to $X$.
\end{example}

\subsection{Finite affine rank}\label{sec:finite-rank}
\begin{definition}[Affine rank]\label{def:affine}
The affine rank $\arank Z$ is the supremum of the topological
dimensions of convex subsets of normed spaces admitting isometric
embeddings into $Z$. It is bounded by the topological dimension of $Z$.
\end{definition}

\paragraph{Recovering the coordinate projections.}
The uniqueness statements we shall use concern factor fibers
through a fixed point. We explain why a matching of these fibers
at one point suffices to match the decompositions everywhere.

In an $\ell^2$ product fix $o$ and let $F_i(o)$ be the fiber obtained
by varying only coordinate $i$. The coordinate retraction $Q_i$ onto
$F_i(o)$ is determined by this subset. Indeed, for $y\in F_i(o)$,
\[
 d(x,y)^2=d(x,Q_i x)^2+d(Q_i x,y)^2.
\]
The first term collects the squared distances in the coordinates
other than $i$, and the second term is the contribution of coordinate
$i$. Thus $Q_i x$ is the unique nearest point to $x$ in $F_i(o)$
(cf.\ \cite[\S2.1]{L26}).

Suppose now that index $0$ denotes the Euclidean block. As soon as
the non-Euclidean fibers at $o$ have been matched, their retractions
agree under the same permutation. This also determines the Euclidean
fiber and hence its retraction, since
\[
 F_0(o)=\bigcap_{i\ne 0}Q_i^{-1}(o).
\]
For arbitrary $x$, the point $Q_j x$ records the $j$th coordinate
of $x$ in the copy of that factor through $o$. Consequently
\[
 F_i(x)=\{y:Q_j y=Q_j x\ \text{for all }j\ne i\}.
\]
The same permutation therefore matches all fibers at every $x$.
The argument applies equally to the pointed $\ell^2$ products below.

\Needspace{7\baselineskip}
\begin{theorem}[Finite-rank marked decomposition]\label{thm:rank}
Let $S=\HH(Z)$ with $Z$ complete $\CAT(0)$ of finite affine rank. Then
\[
 Z\iso\R^n\lp Z_1\lp \cdots\lp Z_k
\]
with irreducible $Z_i$ different from points and lines. This gives \eqref{eq:decomp}.
The Euclidean fiber and the irreducible non-Euclidean fibers through a given point, hence also
their hyperbolic lifts, are unique up to permutation of the non-Euclidean factors.
The same permutation works at every point. Up to marked isometries of factors and reordering, the finite marked
factorizations are precisely the lifts of the groupings
\[
 E_a=V_a\lp \prod_{i\in I_a}^{\ell^2}Z_i,\qquad
 \R^n=\bigoplus_{a=1}^m V_a,\qquad
 \{1,\ldots,k\}=\bigsqcup_{a=1}^m I_a ,
\]
where the splitting is orthogonal. Allow $I_a=\varnothing$ and $V_a=0$.
\end{theorem}
\begin{proof}
The space $Z$ is geodesic, since it is $\CAT(0)$. By the finite
affine-rank hypothesis, the metric de Rham theorem of
Foertsch--Lytchak \cite[Theorem~1.1]{FL08} gives the stated
decomposition of $Z$. Each factor is a closed convex coordinate
slice by Lemma~\ref{lem:base}, and hence complete $\CAT(0)$.
Theorem~\ref{thm:recognition} lifts the decomposition to
\eqref{eq:decomp} and shows that each $\HH(Z_i)$ is
marked-irreducible. At a fixed $o\in Z$, uniqueness in
\cite[Theorem~1.1]{FL08} identifies the non-Euclidean factor fibers
up to permutation. The preceding argument extends this identification
to all points and to the Euclidean fiber. Extending the fibers over
all heights gives the assertion for the hyperbolic lifts.

Now consider an arbitrary finite marked factorization of $S$.
By Theorem~\ref{thm:recognition}, its exact boundary coordinates give
an isometry $Z\iso E_1\lp\cdots\lp E_m$. Each $E_a$ is a complete
$\CAT(0)$ slice of $Z$, and any isometric embedding into $E_a$
can be composed with the inclusion of that slice. Hence
$\arank E_a\le\arank Z<\infty$. Apply \cite[Theorem~1.1]{FL08} to each
base $E_a$, obtaining decompositions
\[
 E_a\iso\R^{n_a}\lp\prod_{j\in J_a}^{\ell^2}W_{a,j}
\]
with irreducible factors $W_{a,j}$ different from points and lines.

Combining the Euclidean summands gives a second de Rham decomposition
of $Z$. By uniqueness, the fibers belonging to the $W_{a,j}$ match
those of the $Z_i$ at $o$ and hence everywhere. Let $I_a$ consist
of the indices matched with the factors of $E_a$. On the common
Euclidean fiber, choose the coordinates of $o$ as origins in both
decompositions. The comparison isometry from $\bigoplus_a\R^{n_a}$
onto $\R^n$ then fixes the origin and is orthogonal. The images
$V_a$ of the summands give exactly the asserted splitting.
Conversely, taking any such orthogonal splitting and partition of
the indices and grouping the coordinates yields an $\ell^2$
decomposition of $Z$. It lifts by Theorem~\ref{thm:recognition}.
\end{proof}

In particular, $\HH(\R^n)\iso\Hyp^{n+1}$ is the maximal
real-hyperbolic block. Indeed, a marked real-hyperbolic factor has
Euclidean base by \eqref{eq:exact-horosphere}, so its base must come
from an orthogonal summand of $\R^n$. For $n=0$ the block is the
marked-line unit. For $n>1$ the freedom to choose an orthonormal
basis precludes a canonical splitting into lines.

\subsection{Proper spaces without a dimension bound}\label{sec:proper}
For proper spaces the metric de Rham theorem of Lytchak allows
countably many irreducible factors. We first specify the meaning of
the product and its relation to the finite synchronized products.

\begin{definition}[Pointed products]\label{def:completed}
For finite or countable $I$ and pointed metric spaces $(Z_i,o_i)$ write
\[
 P(o)=\prod_{i\in I}^{\ell^2}(Z_i,o_i)
 =\left\{z\in\prod_{i\in I} Z_i:\sum_i d_i(z_i,o_i)^2<\infty\right\},
 \qquad d(z,w)^2=\sum_i d_i(z_i,w_i)^2 .
\]
For marked A/B spaces with exact punctured boundaries $Z_i$ and chosen
$o_i\in Z_i$, their \emph{A/B-completed Busemann product} is
$\HH(P(o))$ with its standard marking.
\end{definition}

\paragraph{Completion.}
Suppose that all $Z_i$ are complete $\CAT(0)$ spaces. A Cauchy
sequence $(z^k)$ in $P(o)$ is Cauchy in each coordinate. Denote
the coordinatewise limit by $z=(z_i)$. For fixed $k$, Fatou's
lemma gives
\[
 \sum_i d_i(z_i^k,z_i)^2
 \le \liminf_{\ell\to\infty}d(z^k,z^\ell)^2.
\]
The right-hand side is finite and tends to zero as $k\to\infty$.
By the triangle inequality in $\ell^2$ we have $z\in P(o)$, and
$z^k\to z$ in the product metric. Joining two tuples by coordinate
segments with a common proportional parameter gives a segment in
$P(o)$. Indeed, the distance from its initial point at parameter
$t\in[0,1]$ is $t$ times the distance between the endpoints, and
the same calculation applies on each subinterval. Summing the
$\CAT(0)$ inequalities for squared distance along these segments
gives the $\CAT(0)$ inequality in $P(o)$.

For $I=\varnothing$ the base product is a point and its extension
is the marked line. For nonempty finite $F\subseteq I$, identify the synchronized
product of the $\HH(Z_i)$, $i\in F$, with the extension of their
base product by \eqref{eq:finiteH}. Inserting the omitted coordinates
$(t,o_i)$ at the common height $t$ gives an isometric embedding into
$\HH(P(o))$ by \eqref{eq:H-cosh}. If $z^F$ is obtained from $z\in P(o)$
by replacing $z_i$ by $o_i$ outside $F$, then
\[
 d(z,z^F)^2=\sum_{i\notin F}d_i(z_i,o_i)^2\longrightarrow0
\]
as the finite sets $F$ exhaust $I$. By \eqref{eq:sameheight},
$(t,z^F)$ converges to $(t,z)$ in the extension. Thus $\HH(P(o))$
is precisely the metric completion of the union of the finite
products. In particular, the countable construction requires no
infinite subtraction of height terms in \eqref{eq:speed}.

\paragraph{Basepoints.}
The triangle inequality in $\ell^2$ gives $P(o')=P(o)$ as subsets
of the Cartesian product whenever $o'\in P(o)$. The converse follows
from $o'\in P(o')$.

Suppose $P(o)$ is proper and the factors are geodesic. We claim
that there is a finite $F\subseteq I$ with
\begin{equation}\label{eq:tail}
  \sum_{i\notin F}\diam(Z_i)^2<\infty .
\end{equation}
Indeed, put $D_i=\sup_{z_i\in Z_i}d_i(o_i,z_i)$. Since
$\diam(Z_i)\le 2D_i$, failure of \eqref{eq:tail} would imply
$\sum_{i\notin F}D_i^2=\infty$ for every finite $F$. We could then
choose successively disjoint finite blocks $B_k$ and tuples $x^k$
agreeing with $o$ outside $B_k$ such that
\[
 d(o,x^k)^2=\sum_{i\in B_k}d_i(o_i,x_i^k)^2>1.
\]
On the coordinate segments from $o$ to $x^k$ take the common
fraction $1/d(o,x^k)$, obtaining a point $y^k$ at distance one
from $o$. By disjointness of the blocks,
\[
 d(y^k,y^\ell)^2=d(y^k,o)^2+d(o,y^\ell)^2=2
 \qquad(k\ne\ell).
\]
This contradicts compactness of the closed unit ball. It follows
from \eqref{eq:tail} that only finitely many factors can be
unbounded and that every tuple belongs to $P(o)$. The product
therefore has the same domain and metric for every choice of $o$.

Without properness even the unpointed isometry type can change.
For $Z_i=[0,1]$, $i\in\mathbb N$, the zero tuple of $P(0)$ cannot
be the midpoint of two distinct tuples, since midpoints are computed
coordinatewise. In $P((1/2)_i)$ the coordinates of every tuple tend
to $1/2$. Varying an interior coordinate by equal amounts in the
two directions exhibits the tuple as a nontrivial midpoint.

The geodesic hypothesis also matters. Take $Z_i=\{0,i,2i\}\subset\R$
for $i\ge1$. Every bounded ball in $P(o)$ is finite, since changing
coordinate $i$ costs at least $i$. Every element of $P((i)_i)$
agrees with $(i)_i$ in all sufficiently late coordinates. In any
one of those coordinates, replacing $i$ by $0$ and $2i$ gives two
distinct tuples with the original tuple as midpoint. In $P(0)$
the zero tuple cannot be such a midpoint, by the Euclidean midpoint
formula in $\ell^2$.

\Needspace{7\baselineskip}
\begin{theorem}[Proper marked decomposition]\label{thm:proper}
For a proper A/B space $S=\HH(Z)$ one has
\begin{equation}\label{eq:proper}
 Z\iso\R^n\lp \prod_{i\in I}^{\ell^2}(Z_i,o_i)
\end{equation}
with $n<\infty$, $I$ finite or countable, and $Z_i$ proper irreducible
$\CAT(0)$ spaces different from points and lines. The completed
decomposition has maximal real-hyperbolic block $\Hyp^{n+1}$ and
marked-irreducible factors $\HH(Z_i)$. The fiber uniqueness and
grouping assertions of Theorem~\ref{thm:rank} hold with $I$ in place of
$\{1,\ldots,k\}$, allowing countably many indices in each group.
The same description holds for height-preserving identifications with
countable A/B-completed products, allowing countably many groups.
Here the basepoints specify the product domain and need not be
preserved by the marked isometries.
\end{theorem}
\begin{proof}
Since $S=\HH(Z)$ is proper, the base $Z$ is proper by
Lemma~\ref{lem:H-distance}. Apply Lytchak's decomposition theorem
\cite[Theorem~D]{L26} to $Z$. This gives \eqref{eq:proper} and
uniqueness of the factor fibers at $o=(0,(o_i))$. As in the
finite-rank case, the coordinate retractions are determined by
these fibers, which proves uniqueness with the same permutation
at every point. Each factor is a closed convex slice by
Lemma~\ref{lem:base}, hence proper and complete $\CAT(0)$.

Lifting \eqref{eq:proper} gives the completed decomposition of
Definition~\ref{def:completed}. Each $\HH(Z_i)$ is marked-irreducible
by Theorem~\ref{thm:recognition}, and the maximal Euclidean block
lifts to $\Hyp^{n+1}$. As before, any real-hyperbolic factor has
Euclidean base.

Consider first a finite marked factorization of $S$. By
Theorem~\ref{thm:recognition} it induces a finite decomposition of
$Z$ into bases $E_a$. If instead we are given a height-preserving
identification with a countable A/B-completed product, its target
is by definition the extension of a pointed product of bases $E_a$.
In this case Lemma~\ref{lem:base} gives the base isometry directly.
In either case we have a decomposition
\[
 Z\iso\prod_{a\in A}^{\ell^2}(E_a,e_a),
\]
where we may take $e_a$ to be the coordinates of $o$. Each $E_a$
is proper as a closed slice of $Z$, so \cite[Theorem~D]{L26}
applies to each of them.

Refine the $E_a$ into their Euclidean blocks and irreducible
non-Euclidean factors, using the coordinates of $e_a$ as basepoints.
Only finitely many $E_a$ can have nonzero Euclidean blocks, since
each such $E_a$ is unbounded and \eqref{eq:tail} applies to the
product over $A$. Combine these Euclidean blocks into a single
finite-dimensional one. For the other factors, expanding the
squared distance to $o$ as an iterated sum of nonnegative terms
shows that a tuple belongs to the refined product exactly when it
belongs to the original one. The same rearrangement for distances
between two tuples proves that the refinement is isometric.

We have thus obtained another decomposition of the form
\eqref{eq:proper}. Uniqueness at $o$ and the projection argument
identify all its non-Euclidean fibers with those of \eqref{eq:proper}
up to a single permutation. Centering the Euclidean fibers at $o$
again gives the orthogonal splitting, just as in
Theorem~\ref{thm:rank}. This proves the asserted grouping and the
maximality of the real-hyperbolic block.

Conversely, group the irreducible factors and the orthogonal
summands of $\R^n$ as indicated. The same calculation with sums of
squared distances yields an isometric decomposition of $Z$ into the
grouped bases. Finite groupings lift by Theorem~\ref{thm:recognition}
and countable ones by Definition~\ref{def:completed}. The basepoint
independence proved above shows that the factor isometries need
not preserve the chosen basepoints.
\end{proof}

\Needspace{9\baselineskip}
\paragraph{Proof of Theorem~\ref{thm:main}.}
Since every point of $X$ lies on a line, $\cG(X)=X$ and the
punctured boundary $Z$ is nonempty. The length hypothesis gives
approximate midpoints in $Z$. Theorem~\ref{thm:FR} now shows that
$Z$ is complete $\CAT(0)$ and gives a height-preserving isometry
$\HH(Z)\to X$ onto the whole space. Its verticals map to the pole
lines with the prescribed positive endpoints. Thus $X$ is strongly
visible at $\omega$ and the isometry induces the identity on $Z$.
Theorem~\ref{thm:recognition} gives the decomposition correspondence.
The remaining assertions follow from Theorem~\ref{thm:rank} in the
finite-rank case and Theorem~\ref{thm:proper} in the proper case.
\nobreak\hfill$\square$

\begin{remark}[Normalization]\label{rem:normalization}
For a fixed pole, formula \eqref{eq:Hamenstadt} gives
$r_{b+a}=e^{-a}r_b$. To see the effect of this scaling in the
interior, let $sZ$ denote $Z$ with distances multiplied by $s>0$.
By \eqref{eq:H-cosh} the map
\[
 \HH(sZ)\longrightarrow\HH(Z),\qquad
 (t,z)\longmapsto(t+\log s,z)
\]
is an isometry preserving the pole. It preserves the numerical
height precisely when $s=1$. Thus fixing only the pole allows one
common scale for all the boundary factors together. Fixing the
Busemann function removes this freedom. Section~\ref{sec:poles}
treats changes of pole.
\end{remark}

\Needspace{9\baselineskip}

\section{Inversion and changes of pole}\label{sec:poles}
We first distinguish a change of marking in one factor of a Busemann
product from a change of pole in a fixed space. In the latter case
the exact \HM{} metric changes by a metric inversion. We shall
see that for an A/B space the centers of inversion preserving the
length property are precisely the cone vertices of the base.
This will allow us to describe the set of admissible poles in terms
of the decompositions of Sections~\ref{sec:joins} and~\ref{sec:derham}.

\subsection{Factor markings and changes of pole}\label{sec:markings}
Let $M$ be complete $\CAT(-1)$ and suppose an isometry $A:M\to M$
carries one marking to another, so $A\omega=\omega'$ and
$b_{\omega'}\circ A=b_\omega$. In real hyperbolic space such an $A$
can be chosen to fix a prescribed point if both Busemann functions
vanish there, by transitivity of the point stabilizer on ideal points.
For any marked partner $(Y,b_Y)$, $A\times\id_Y$ carries
\[
 \{(x,w):b_\omega(x)=b_Y(w)\}\quad\text{onto}\quad
 \{(x,w):b_{\omega'}(x)=b_Y(w)\}.
\]
Along an absolutely continuous curve the common height is unchanged,
and so are the metric speeds of the two coordinate curves. Applying
\eqref{eq:action} to the map and its inverse gives a marked isometry
between the two products. On the other hand, for the image of $(x,w)$
to lie in the original synchronized subset we would need
$b_\omega(Ax)=b_Y(w)$. The hypothesis only gives
$b_{\omega'}(Ax)=b_Y(w)$.

We now keep the space $X$ fixed and change its pole. We use the same
interior basepoint $o$ for both normalizations and write $r_{\xi,o}$
for the exact \HM{} metric associated with the Busemann function
at $\xi$ vanishing at $o$.

\begin{lemma}[Change of pole]\label{lem:change}
Let $X$ be complete $\CAT(-1)$, $o\in X$ and
$\omega,a\in\bd X$ distinct. Put $Z=\bd X\setminus\{\omega\}$,
$d=r_{\omega,o}$ and $c_a=\rho_o(a,\omega)^{-2}$. On
$(Z\setminus\{a\})\cup\{\omega\}$ one has, for $x,y\in Z\setminus\{a\}$,
\begin{align}
 r_{a,o}(x,y)&=c_a\,\frac{d(x,y)}{d(x,a)d(y,a)},\label{eq:invfinite}\\
 r_{a,o}(x,\omega)&=\frac{c_a}{d(x,a)}.\label{eq:invpole}
\end{align}
\end{lemma}
\begin{proof}
For $x\in Z\setminus\{a\}$ the formula \eqref{eq:Hamenstadt}
at the old pole gives
\[
 \rho_o(x,a)=d(x,a)\rho_o(x,\omega)\rho_o(a,\omega).
\]
Substituting this identity for both denominator factors at the
new pole, we find
\begin{align*}
 r_{a,o}(x,y)
 &=\frac{\rho_o(x,y)}{\rho_o(x,a)\rho_o(y,a)}\\
 &=\frac{1}{\rho_o(a,\omega)^2d(x,a)d(y,a)}
   \frac{\rho_o(x,y)}{\rho_o(x,\omega)\rho_o(y,\omega)}.
\end{align*}
The last quotient is $d(x,y)$, proving \eqref{eq:invfinite}.
When one argument is the old pole, the same substitution gives
\[
 r_{a,o}(x,\omega)
 =\frac{\rho_o(x,\omega)}{\rho_o(x,a)\rho_o(a,\omega)}
 =\frac{1}{d(x,a)\rho_o(a,\omega)^2}.\qedhere
\]
\end{proof}

\paragraph{Inversion and normalization.}
Let $(Z,d_Z)$ be a $\CAT(0)$ space and $a\in Z$. The metric inversion
$I_a Z$ is the set $(Z\setminus\{a\})\cup\{\infty\}$ with distances
\[
 d^a(x,y)=\frac{d_Z(x,y)}{d_Z(x,a)d_Z(y,a)},\qquad
 d^a(x,\infty)=\frac{1}{d_Z(x,a)}.
\]
For finite $x,y,z$ the triangle inequality for $d^a$ becomes, after
clearing denominators,
\[
 d_Z(x,y)d_Z(z,a)
 \le d_Z(x,z)d_Z(y,a)+d_Z(z,y)d_Z(x,a).
\]
This is Ptolemy's inequality in $Z$ \cite{FLS07}. The inequalities
involving $\infty$ reduce to the ordinary and reverse triangle
inequalities for $d_Z$. We include $\infty$ even for bounded $Z$,
since it represents the old pole in Lemma~\ref{lem:change}.

When $Z$ is complete, this inversion is realized exactly in
$X=\HH(Z)$. Take $p=(0,a)$ in height coordinates. By
\eqref{eq:exact-horosphere} we have $r_{\omega,p}=d_Z$. Since $p$
lies on the vertical joining $a$ to $\omega$, the Gromov product
$(a|\omega)_p$ vanishes. Thus $\rho_p(a,\omega)=1$ and
Lemma~\ref{lem:change} gives $r_{a,p}=d^a$.

For later use we compute the scale at an arbitrary $o=(h_0,z_0)$.
Set $y_0=e^{-h_0}$ and $Q=y_0^2+d_Z(a,z_0)^2$. Along the positive
vertical from $p$ toward $a$, \eqref{eq:H-cosh} yields
\[
 2\cosh d_X(o,(T,a))
 =e^{T-h_0}+e^{h_0-T}+e^{T+h_0}d_Z(a,z_0)^2
 =\frac{Qe^T+e^{-T}}{y_0}.
\]
Consequently the Busemann function at $a$ vanishing at $p$ satisfies
\[
 b_{a,p}(o)=\lim_{T\to\infty}\bigl(d_X(o,(T,a))-T\bigr)
 =\log(Q/y_0).
\]
At the standard pole we have $b_{\omega,p}(o)=h_0$.
The scaling rule following \eqref{eq:Hamenstadt} therefore gives
\[
 r_{a,o}=(Q/y_0)d^a,\qquad r_{\omega,o}=d_Z/y_0.
\]

\paragraph{Midpoints.}
For $b,m\in Z\setminus\{a\}$ the inversion formulas give
\[
 m\text{ is a midpoint of }\infty,b\text{ in } I_a Z
 \quad\Longleftrightarrow\quad
 b\text{ is a midpoint of }a,m\text{ in } Z .
\]
Indeed, the two midpoint equalities in the inverted metric read
\[
 \frac{1}{d_Z(a,m)}
 =\frac{d_Z(b,m)}{d_Z(a,b)d_Z(a,m)}
 =\frac{1}{2d_Z(a,b)}.
\]
Equivalently, $d_Z(a,m)=2d_Z(a,b)=2d_Z(b,m)$.

\subsection{The hyperbolic halfspace}\label{sec:half}
\begin{example}[The hyperbolic halfspace]\label{ex:half}
Even when two poles lie in the ideal boundary of the same maximal
real-hyperbolic factor slice, passing from one to the other can destroy
both strong visibility and the length property of the exact metric.

For $Z=\R\lp [0,\infty)$, use $y=e^{-h}$ to write
\begin{equation}\label{eq:half}
 S=\HH(Z)=\{(u,v,y):v\ge0,\ y>0\}\subset\Hyp^3,\qquad
 ds^2=\frac{du^2+dv^2+dy^2}{y^2}.
\end{equation}
This closed convex hyperbolic halfspace is a proper A/B space.
Every point lies on a vertical line in $S$, giving strong visibility
at the standard pole $\omega=\infty$. The splitting of $Z$ lifts to
\[
 S\iso\Hyp^2\bx\HH([0,\infty)).
\]
The first factor is the maximal marked real-hyperbolic block,
since the ray has no line factor. Choose $a=(0,1)\in Z$ and
$o=(0,1,1)\in S$. The poles $\omega$ and $a$ are the ends of the
vertical through $o$ in the factor slice $v=1$.

In the first factor, the isometry $(u,y)\mapsto(u,y)/(u^2+y^2)$ fixes $(0,1)$
and swaps $\infty$ and $0$. Acting on this factor alone changes
the first $y$-coordinate to $1/y$ at $u=0$ and leaves
the partner's coordinate $y$ unchanged. For $y\ne1$ this breaks the
original synchronization.

Now change the pole in the fixed space $S$. Since $h(o)=0$ and
$o$ lies over $a$, we have $r_{\omega,o}=d_Z$ and $r_{a,o}=d^a$.
Put $b=(0,0)$. If $m$ were a midpoint of $\omega,b$ for $d^a$,
then $b$ would be the Euclidean midpoint of $a,m$ by the criterion
above. The only candidate is $m=2b-a=(0,-1)$, which lies outside $Z$.
Thus $r_{a,o}$ is not geodesic. By Theorem~\ref{thm:FR}, even the
existence of approximate midpoints for every pair would imply
geodesicity, so $r_{a,o}$ cannot be a length metric.

The same missing point obstructs strong visibility at $a$. Take
$q=(0,0,1)$. In the plane $u=0$ the unique ambient hyperbolic line
through $q$ with endpoint $a$ is the semicircle $v^2+y^2=1$.
Its continuation past $q$ lies in $v<0$ and has other endpoint $m$.
Since $S$ is convex, every geodesic in $S$ is also an ambient
geodesic. The ray from $q$ to $a$ therefore has no continuation
past $q$ in $S$. Figure~\ref{fig:halfspace} shows how this failure of
extension and the missing midpoint arise from the same point $m$.

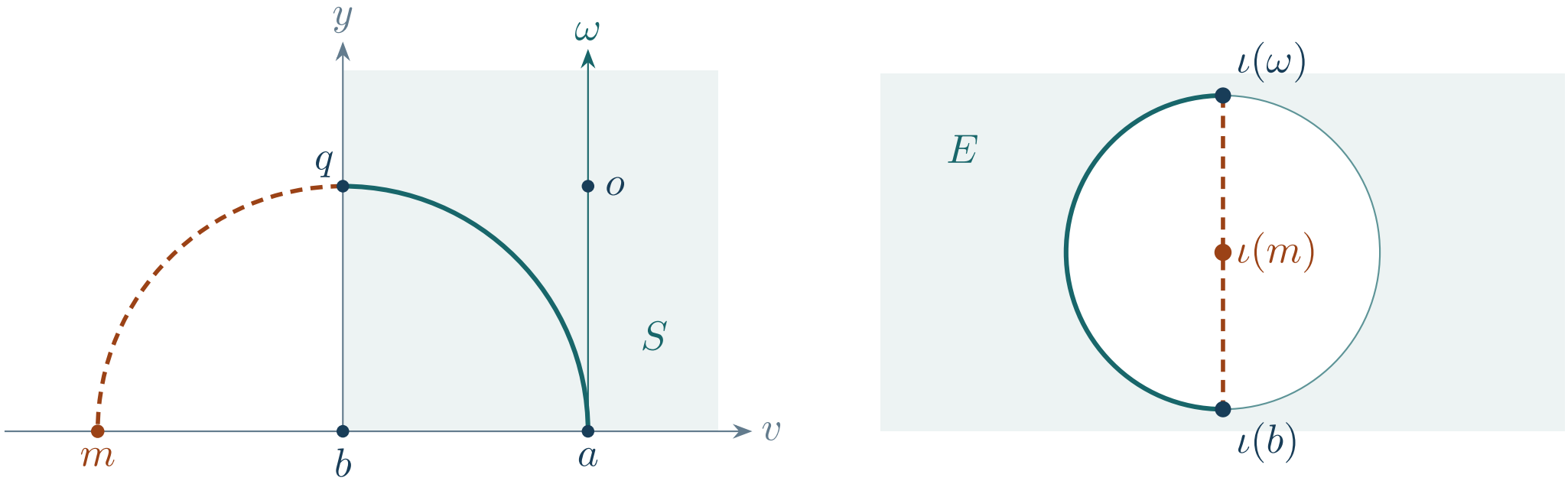
\begin{figure}[!htb]
\centering
\begin{tikzpicture}[x=2.12cm,y=2.12cm,font=\small,>=Stealth,
  visiblepart/.style={line width=1.15pt,sea},
  missingpart/.style={tone,line width=1.05pt,densely dashed},
  every node/.style={inner sep=2pt}]
\fill[sea!8] (0,0) rectangle (1.53,1.47);
\draw[ink!68,->] (-1.38,0)--(1.67,0) node[right] {$v$};
\draw[ink!68,->] (0,0)--(0,1.59) node[above] {$y$};
\draw[sea,->] (1,.01)--(1,1.56) node[above] {$\omega$};
\draw[visiblepart] (1,0) arc[start angle=0,end angle=90,radius=1];
\draw[missingpart] (0,1) arc[start angle=90,end angle=180,radius=1];
\foreach \x/\lab in {0/b,1/a}
  \fill[ink] (\x,0) circle(1.55pt) node[below=2pt] {$\lab$};
\fill[tone] (-1,0) circle(1.65pt) node[below=2pt] {$m$};
\fill[ink] (1,1) circle(1.55pt) node[right=2pt] {$o$};
\fill[ink] (0,1) circle(1.55pt) node[above left] {$q$};
\node[sea] at (1.27,.39) {$S$};
\begin{scope}[shift={(3.59,.73)},scale=1.28]
\fill[sea!8] (-1.09,-.57) rectangle (1.09,.57);
\fill[white] (0,0) circle(.5);
\draw[sea!70] (0,0) circle(.5);
\draw[visiblepart] (0,.5) arc[start angle=90,end angle=270,radius=.5];
\draw[missingpart] (0,.5)--(0,-.5);
\fill[ink] (0,.5) circle(1.55pt) node[above right=1pt] {$\iota(\omega)$};
\fill[ink] (0,-.5) circle(1.55pt) node[below right=1pt] {$\iota(b)$};
\fill[tone] (0,0) circle(1.65pt) node[right=1pt] {$\iota(m)$};
\node[sea] at (-.83,.33) {$E$};
\end{scope}
\end{tikzpicture}
\caption{The hyperbolic halfspace of Example~\ref{ex:half}. In the
slice $u=0$ (left), the dashed continuation past $q$ leaves $S$
and ends at $m$. After inversion at $a$ (right), only the endpoints
of the dashed diameter belong to $E$. Its midpoint $\iota(m)$ is the
center of the excluded disk.}
\label{fig:halfspace}
\end{figure}

For the right panel, consider Euclidean inversion
\[
 \iota(x)=\frac{x-a}{|x-a|^2}\quad(x\in\R^2\setminus\{a\}),\qquad
 \iota(\omega)=0.
\]
The identities
\[
 |\iota(x)-\iota(x')|=\frac{|x-x'|}{|x-a||x'-a|},\qquad
 |\iota(x)|=\frac{1}{|x-a|}
\]
identify the exact metric $d^a$ with the \emph{restricted} Euclidean
distance on the image
\begin{equation}\label{eq:disk}
 E=\{(U,V):U^2+(V+\tfrac12)^2\ge\tfrac14\}.
\end{equation}
Indeed, for $(U,V)=\iota(u,v)\ne(0,0)$ the inverse formula gives
$v=1+V/(U^2+V^2)$. Thus $v\ge0$ is equivalent to
$U^2+V^2+V\ge0$, and the origin itself lies on the circle.
The points $\iota(\omega)=(0,0)$ and $\iota(b)=(0,-1)$ are
diametrically opposite. Their Euclidean midpoint $\iota(m)$ is the
center of the excluded disk.

The intrinsic metric $d_{\rm len}$ of $E$ satisfies
\[
 d^a\le d_{\rm len}\le(\pi/2)d^a.
\]
Every connecting curve has length at least the Euclidean distance
of its endpoints, giving the first inequality.
For the second, replace the part of a chord inside the disk, if any,
by the shorter boundary arc. For a central angle $0<\theta\le\pi$
the arc-to-chord ratio is $\theta/(2\sin(\theta/2))\le\pi/2$.
The bound is sharp for $\iota(\omega),\iota(b)$. Indeed,
nearest-point projection onto the closed disk maps $E$ onto its
circle without increasing lengths and fixes both endpoints. Any
connecting curve thus has length at least that of a semicircle.
By the metric comparison, every closed $d_{\rm len}$-ball is bounded
and closed in the Euclidean metric on the closed set $E$. Hence
$d_{\rm len}$ is a proper length metric and is geodesic.

Translations in $u$ and positive dilations give the same failure of
geodesicity and strong visibility for every finite pole with $v>0$.
For $a'=(u',0)$, Euclidean inversion in a sphere centered at $(u',0,0)$
preserves the halfspace and induces a hyperbolic isometry interchanging
$a'$ and $\omega$. Among the slices $v=\mathrm{constant}$,
only $v=0$ has both properties at its finite ideal endpoints.
\end{example}

\subsection{Rigidity of metric inversions}\label{sec:inv-rigidity}
\begin{definition}[Cone vertices and admissible poles]\label{def:tips}
For $Z$ complete $\CAT(0)$, let $\Tip(Z)$ be its set of metric cone
vertices, allowing the one-point cone. For $X=\HH(Z)$, let
$\Pgeo(X)$ consist of the poles $\eta$ at which $X$ is strongly
visible and $r_{\eta,o}$ is geodesic. This is independent of $o$
by the scaling rule following \eqref{eq:Hamenstadt}. Since the vertical lines cover
$X$, Theorem~\ref{thm:FR} gives strong visibility at every pole whose exact
metric is a length metric.
\end{definition}

\paragraph{Strong visibility.}
Fix $a\in Z$. Having midpoints for all pairs $\infty,b$ in $I_a Z$
is equivalent to the extension of every nonconstant segment $[a,b]$
to a ray from $a$. In fact, the criterion in Section~\ref{sec:markings}
gives a point $b_1$ such that $b$ is the midpoint of $[a,b_1]$.
Starting with $b_0=b$ and repeating the construction gives segments
$[a,b_j]$ of lengths $2^jd_Z(a,b)$. By uniqueness of segments they
are nested, so their union is the desired ray. Conversely, on such
a ray the point at twice the distance of $b$ gives the required
inverted midpoint.

We claim that this extension property is equivalent to strong
visibility of $\HH(Z)$ at $a$. Write points as $(y,b)$ with $y=e^{-h}$.
The vertical over $a$ deals with $b=a$. Suppose $D=d_Z(a,b)>0$.
By Lemmas~\ref{lem:H-distance} and~\ref{lem:H-boundary}, the line
joining $a$ to a finite ideal point $m\ne a$ is the semicircle in
the strip over $[a,m]$ with diameter $[a,m]$ at $y=0$. These lines
and the vertical over $a$ exhaust the possibilities by uniqueness
of a line with prescribed ideal ends. At horizontal distance $D$
from $a$, the equation of the semicircle is
\[
 \bigl(D-\tfrac12d_Z(a,m)\bigr)^2+y^2=\tfrac14d_Z(a,m)^2.
\]
Thus $(y,b)$ lies on the line precisely when
\[
 b\in[a,m],\qquad D\,d_Z(b,m)=y^2.
\]
Strong visibility applied at $(D,b)$ gives a doubling of $[a,b]$,
and we have seen that doubling suffices for extension. Conversely,
given an extending ray, choose $m$ on it at distance $D+y^2/D$
from $a$ to obtain the line through $(y,b)$.

Midpoints for pairs of finite points impose a further restriction.
On a tripod of three infinite rays take $a,x,y$ at unit distance
from the center on distinct arms. Every segment from $a$ extends,
so strong visibility holds at $a$. We have $d^a(x,y)=2/(2\cdot2)=1/2$.
As $d_Z(a,x)=d_Z(a,y)$, a finite point equidistant from $x,y$ in
the inversion is also equidistant from them in the tripod. It lies
on the arm of $a$ at some distance $s\ne1$ from the center, with
common inverted distance
\[
 \frac{1+s}{2|1-s|}\ge\frac12.
\]
The common distance of $\infty$ is also $1/2$. Thus no point can
have the required midpoint distances $1/4$.

\paragraph{Comparison at the two centers.}
For a $\CAT(0)$ space with geodesic inversion, Buckley, Falk and Wraith
\cite[Proposition~6.2]{BFW09} prove flatness of triangles based at
the inversion center and obtain a convex subset of a Euclidean cone.
Radial extension then gives the entire cone over the realized directions.
We give a direct argument using comparison angles.

\begin{lemma}[Inversion rigidity]\label{lem:inv-rigidity}
Let $Z$ be complete $\CAT(0)$ and $a\in Z$. Then $I_aZ$ is
$\CAT(0)$ if and only if $a\in\Tip(Z)$. In this case $I_aZ\iso Z$.
\end{lemma}
\begin{proof}
If $Z=\{a\}$, then $I_a Z=\{\infty\}$ and the assertion is
immediate. Suppose now that $I_a Z$ is $\CAT(0)$ and $Z\ne\{a\}$.

\emph{Radial extension.}
Since $I_a Z$ is geodesic, every pair $\infty,b$ admits a midpoint.
By the doubling argument above, every $b\ne a$ lies on a unit-speed
ray from $a$. At this stage different extensions of the same segment
are allowed. We shall show that comparison in the two metrics forces
the cone cosine law, which also gives uniqueness of the extensions.

\emph{Comparison angles.}
For unit-speed rays $\alpha,\beta$ from $a$, put
$A(u)=\alpha(1/u)$, $B(u)=\beta(1/u)$ for $u>0$, and
$A(0)=B(0)=\infty$. These are unit-speed rays in $I_aZ$. Indeed,
for $u,v>0$,
\[
 d^a(A(u),A(v))=\frac{|1/u-1/v|}{(1/u)(1/v)}=|u-v|,
 \qquad d^a(A(u),\infty)=u,
\]
and similarly for $B$. For $r,s>0$ the Euclidean comparison angles satisfy
\[
 \widetilde\angle_a(\alpha(r),\beta(s))
 =\widetilde\angle_\infty(A(1/r),B(1/s)).
\]
Indeed, writing $D=d_Z(\alpha(r),\beta(s))$, the three side lengths
change from $r,s,D$ to $1/r,1/s,D/(rs)$. Thus the inverted
comparison triangle is scaled by $1/(rs)$ with the adjacent sides
interchanged. This also covers angles zero and $\pi$.

Keep $s$ fixed and increase $r$. By the monotonicity of comparison
angles in a $\CAT(0)$ space \cite[Proposition~II.3.1]{BH99}, the left
side is nondecreasing. The same result in $I_a Z$ makes the right
side nonincreasing, since $1/r$ decreases. Hence the comparison
angle is independent of $r$, and the identical argument applies
to $s$. Letting both $r$ and $s$ tend to zero identifies this
constant with the Alexandrov angle $\theta=\angle_a(\alpha,\beta)$.
The Euclidean cosine law, first at equal and then at arbitrary radii,
now gives
\begin{align}
 d_Z(\alpha(r),\beta(r))&=2r\sin(\theta/2),\label{eq:samerad}\\
 d_Z(\alpha(r),\beta(s))^2&=r^2+s^2-2rs\cos\theta.\label{eq:coslaw}
\end{align}

\emph{The link.}
If two rays meet at a positive radius, \eqref{eq:samerad} forces
$\theta=0$ and hence equality at every radius. Thus evaluation at
radius one maps the set $L$ of unit-speed rays from $a$ bijectively
onto the unit sphere in $Z$ about $a$. The Alexandrov angle satisfies
the triangle inequality \cite[Proposition~I.1.14]{BH99} and now
separates distinct rays. For its relation to the chordal distance
we have
\[
 \frac{2\theta}{\pi}\le
 d_Z(\alpha(1),\beta(1))=2\sin(\theta/2)\le\theta.
\]
An angular Cauchy sequence therefore gives a Cauchy sequence on the
unit sphere. Its limit belongs to that sphere by completeness of $Z$,
and the first inequality gives convergence to the corresponding ray
in $L$. Thus $L$ is complete. By \eqref{eq:coslaw},
$(r,\alpha)\mapsto\alpha(r)$ identifies $C_0(L)$ isometrically with
$Z$, the vertex going to $a$. The cone criterion
\cite[Theorem~II.3.14]{BH99} gives the $\CAT(1)$ property of $L$.

\emph{Converse.}
Let $Z=C_0(L)$ with vertex $a$. The map
\[
 \infty\longmapsto a,\qquad (r,\xi)\longmapsto(1/r,\xi)\quad(r>0)
\]
is a bijection from $I_a Z$ to $Z$ and preserves distances to
the respective vertices. For $r,s>0$, dividing \eqref{eq:cone} by
$r^2s^2$ gives
\[
 d^a((r,\xi),(s,\eta))^2
 =\frac{1}{r^2}+\frac{1}{s^2}-\frac{2}{rs}\cos d_L(\xi,\eta),
\]
which is exactly the squared distance between the two images.
\end{proof}

\subsection{Pole transport by an interior isometry}\label{sec:poletransport}

The radial inversion in Lemma~\ref{lem:inv-rigidity} extends to an
isometry of the exponential extension. Allowing a common dilation
in the formula will enable us to fix the interior point used to
normalize the two boundary metrics.

\begin{lemma}[Lifting a cone inversion]\label{lem:lift}
Let $Z=C_0(L)$ be a complete $\CAT(0)$ cone with vertex $a$.
Use coordinates $p=(y,(r,\xi))$ on $\HH(Z)$, where $y=e^{-h}$
and $r$ is the distance to $a$ in $Z$. Put $Q(p)=y^2+r^2$.
For every $\lambda>0$ the map
\begin{equation}\label{eq:J}
 J_\lambda(p)=
 \left(\frac{\lambda y}{Q(p)},\left(\frac{\lambda r}{Q(p)},\xi\right)\right)
\end{equation}
is an involutive isometry interchanging $\omega$ and $a$.
For any $o\in\HH(Z)$ the choice $\lambda=Q(o)$ fixes $o$.
At $r=0$ the direction is immaterial, including for the one-point cone.
\end{lemma}
\begin{proof}
Write $p=(y,z)$ and $p'=(y',z')$ with $z=(r,\xi)$, $z'=(s,\eta)$.
By Lemma~\ref{lem:H-distance},
\begin{equation}\label{eq:distanceH}
 \cosh d_{\HH(Z)}(p,p')=1+\frac{N(p,p')}{2yy'},
 \qquad N(p,p')=(y-y')^2+d_Z(z,z')^2.
\end{equation}
Put $Q=Q(p)$ and $Q'=Q(p')$. For $rs>0$ write
$\theta=d_L(\xi,\eta)$. The cone law \eqref{eq:cone} gives
\[
 N(p,p')=Q+Q'-2yy'-2rs\cos\theta,
\]
where the last term is taken to be zero if $rs=0$. We have $Q(J_\lambda p)=\lambda^2/Q$
and $Q(J_\lambda p')=\lambda^2/Q'$. Since the directions are
unchanged, the new numerator is
\[
 \frac{\lambda^2}{Q}+\frac{\lambda^2}{Q'}
   -\frac{2\lambda^2}{QQ'}(yy'+rs\cos\theta).
\]
Factoring out $\lambda^2/(QQ')$ gives
\begin{equation}\label{eq:num}
 N(J_\lambda p,J_\lambda p')
 =\frac{\lambda^2}{Q(p)Q(p')}\,N(p,p').
\end{equation}
The denominator $2yy'$ in \eqref{eq:distanceH} acquires the same
factor, so distances are preserved. The second application of
$J_\lambda$ multiplies the new coordinates by
$\lambda/Q(J_\lambda p)=Q/\lambda$, undoing the first multiplication
by $\lambda/Q$. Thus $J_\lambda^2=\id$. On the vertical over $a$
the map is $y\mapsto\lambda/y$, interchanging its two ends. Finally,
for $\lambda=Q(o)$ the coordinate multiplier at $o$ is one.
\end{proof}

\Needspace{7\baselineskip}
\begin{theorem}[Pole rigidity]\label{thm:rigid}
Let $X=\HH(Z)$ with $Z$ complete $\CAT(0)$ and standard pole
$\omega$. For $a\in Z$ the following are equivalent.
\begin{itemize}\setlength{\itemsep}{0pt}\setlength{\parskip}{0pt}
\item[(i)] The exact Hamenst\"adt metric at $a$ is geodesic.
\item[(i$'$)] The exact Hamenst\"adt metric at $a$ is a length metric.
\item[(ii)] $a\in\Tip(Z)$.
\item[(iii)] An isometry of $X$ sends $\omega$ to $a$.
\item[(iv)] For each $o\in X$ there is an involutive isometry fixing
$o$ and interchanging $\omega$ and $a$.
\end{itemize}
In this case $X$ is strongly visible at $a$, and the exact Hamenst\"adt
spaces at $\omega$ and $a$ normalized at the same $o$ are isometric.
For every $o\in X$,
\begin{equation}\label{eq:poles}
 \Pgeo(X)=\{\eta\in\bd X:r_{\eta,o}\ \text{is a length metric}\}
 =\{\omega\}\cup\Tip(Z).
\end{equation}
\end{theorem}
\begin{proof}
Every geodesic metric is a length metric, so (i) implies (i$'$).
Assume (i$'$). The punctured boundary at $a$ contains $\omega$.
Theorem~\ref{thm:FR} therefore makes it complete $\CAT(0)$ for the
exact metric, without any prior assumption of strong visibility at
$a$. Changing the normalizing point only rescales this metric.
At $p=(0,a)$ in height coordinates the metric is precisely $d^a$
by Section~\ref{sec:markings}, with $\omega$ represented by $\infty$.
Thus $I_a Z$ is $\CAT(0)$, and Lemma~\ref{lem:inv-rigidity} gives (ii).

If (ii) holds, choose a cone representation with vertex $a$.
Lemma~\ref{lem:lift} with $\lambda=Q(o)$ gives (iv) for each
prescribed $o$, and (iv) implies (iii).

To see that (iii) implies (i), let $F$ be an isometry with
$F\omega=a$. Since the boundary action of $F$ carries
$\rho_{F^{-1}o}$ to $\rho_o$, the quotient in \eqref{eq:Hamenstadt}
gives
\[
 r_{a,o}(\partial F(\xi),\partial F(\eta))
   =r_{\omega,F^{-1}o}(\xi,\eta)
 \qquad(\xi,\eta\ne\omega).
\]
The metric on the right is a positive multiple of $d_Z$ and is
therefore geodesic. This proves the equivalences. With the choice
of $F$ in (iv) we have $F^{-1}o=o$, giving the asserted isometry
at the same normalization.

Every point of $X$ lies on a complete vertical line with one end
$\omega$. Their images under $F$ cover $X$ by lines with one end
$a$, proving strong visibility there as well. Including the standard
pole gives \eqref{eq:poles}.
\end{proof}

This proves Theorem~\ref{thm:intropole}. Composing the pole interchanges
fixing $o$ shows that the stabilizer of $o$ acts transitively on
$\Pgeo(X)$. Example~\ref{ex:half} shows that even a geodesic,
bilipschitz equivalent path metric does not suffice.

\subsection{Cone vertices and the set of admissible poles}\label{sec:tips}
By \eqref{eq:poles}, the finite admissible poles are precisely the
cone vertices of $Z$. We first describe this set without a dimension
or compactness hypothesis.

\begin{lemma}[Two cone vertices]\label{lem:twovertices}
Any two distinct cone vertices $a,b$ of a complete $\CAT(0)$ space
$Z$ lie on the same fiber of an $\R$-factor. More precisely, a Clifford
translation sends $b$ to $a$. If $\Tip(Z)$ is nonempty, it is a
single fiber of the canonical Hilbert factor of $Z$.
\end{lemma}
\begin{proof}
We combine dilations about $a$ and $b$ to obtain an isometry
of constant displacement. For a cone vertex $c$, denote by $H_c^t$
the radial dilation of ratio $t>0$ and put $m_c(x)=H_c^{1/2}x$.
This is the midpoint of $[c,x]$. In a cone the midpoint inequality
for segments issuing from its vertex is an equality. Indeed, applying
\eqref{eq:cone} at radii $d(c,x)$ and $d(c,x)/2$ on the same ray
and eliminating the cosine gives
\[
 2d(m_c(x),y)^2=d(c,y)^2+d(x,y)^2-\tfrac12d(c,x)^2 .
\]
Apply the identity first at $a$ with $y=m_b(x)$ and use
$d(x,m_b(x))=d(b,x)/2$. A second application at $b$ with $y=a$
then gives
\begin{align*}
 4d(m_a(x),m_b(x))^2
 &=2d(a,m_b(x))^2+\tfrac12d(b,x)^2-d(a,x)^2\\
 &=d(a,b)^2 .
\end{align*}
Each $H_c^t$ is a surjective similarity with inverse $H_c^{1/t}$.
Hence $F=H_b^2\circ H_a^{1/2}$ is a surjective isometry and
\[
 d(Fx,x)=d(H_b^2m_a(x),H_b^2m_b(x))=2d(m_a(x),m_b(x))=d(a,b).
\]
Thus $F$ is a nontrivial Clifford translation. Moreover,
$F(b)=a$ since $m_a(b)=m_b(a)$. By Bridson--Haefliger
\cite[Theorem~II.6.15(1)]{BH99}, $Z$ splits as $\R\lp W'$ with
$F$ acting by a translation along the line factor. In particular
$b$ and $F(b)=a$ belong to the same line-factor fiber.

Every isometry preserves the vertex set. The preceding construction
therefore identifies any nonempty vertex set with one orbit of the
group of Clifford translations. By parts~(3)--(6) of the same theorem,
these orbits are the fibers in a canonical splitting $Z=E\lp W$
with $E$ Hilbert. For the Hilbert factor of general complete metric
spaces see Foertsch--Lytchak--Soultanis \cite[Theorem~1.1]{FLS25}.
\end{proof}

\begin{lemma}[Product vertices]\label{lem:tips}
For a finite or countable pointed $\ell^2$ product $P(o)$ of complete
$\CAT(0)$ spaces as in Definition~\ref{def:completed},
\begin{equation}\label{eq:prodtips}
 \Tip(P(o))=P(o)\cap\prod_{i\in I}\Tip(Z_i).
\end{equation}
\end{lemma}
\begin{proof}
If $v$ is a vertex of $P(o)$, then each $v_i$ is a vertex of $Z_i$
by Lemma~\ref{lem:conefactors}. Conversely, let $v$ belong to the
right-hand side of \eqref{eq:prodtips}. Since $v\in P(o)$, we may
recenter the product at $v$ by Section~\ref{sec:proper}. For a
one-point product there is nothing to prove.

Let $D_t$ act in each coordinate by radial dilation about $v_i$
of ratio $t\ge0$. This is well defined on $P(v)$, since
\[
 \sum_i d_i(v_i,(D_t x)_i)^2=t^2\sum_i d_i(v_i,x_i)^2.
\]
For $u,w$ on the unit sphere about $v$, put
$r_i=d_i(v_i,u_i)$ and $q_i=d_i(v_i,w_i)$. In coordinate $i$,
eliminating the cosine in the cone law \eqref{eq:cone} gives
\[
 d_i((D_tu)_i,(D_sw)_i)^2
 =t^2r_i^2+s^2q_i^2-ts\bigl(r_i^2+q_i^2-d_i(u_i,w_i)^2\bigr).
\]
This holds also when $r_iq_i=0$. All three series on the right
converge absolutely, so summation yields
\[
 d(D_tu,D_sw)^2=(t-s)^2+ts\,d(u,w)^2.
\]
Taking $u=w$ gives a unit-speed ray. For arbitrary $u,w$ and
positive $t,s$ the comparison angle between the two rays is
$2\arcsin(d(u,w)/2)$, independently of the radii. Thus it is their
Alexandrov angle. As in Lemma~\ref{lem:inv-rigidity}, this angle
gives a complete metric on the sphere. Finally, $x\ne v$ has the
unique representation $x=D_tu$ with $t=d(v,x)$ and $u=D_{1/t}x$.
The displayed identity is therefore the cone law on the whole
product.
\end{proof}

The intersection with $P(o)$ in \eqref{eq:prodtips} is essential.
For $Z_i=[0,\infty)$, $i\in\mathbb N$, the only possible vertex is
the zero tuple. It is a vertex for $o_i=0$ and is absent for $o_i=1$,
since in the latter case its squared distances to the basepoints
sum to infinity. In a proper product, \eqref{eq:tail} makes this
intersection redundant and leaves only finitely many unbounded
factors. Every nontrivial cone contains a ray, so only finitely many
such cone factors can occur.

\Needspace{7\baselineskip}
\begin{theorem}[Admissible poles and cone factors]\label{thm:locus}
Let $X=\HH(Z)$ with $Z$ complete $\CAT(0)$, and let $E$ be the
canonical Hilbert factor of $Z$. If $\Tip(Z)$ is empty, only the standard
pole $\omega$ is admissible. Otherwise $B=\Tip(Z)$ is an $E$-fiber,
and $\Pgeo(X)=\bd\HH(B)$ is homeomorphic in the visual subspace
topology to the norm unit sphere of $E\oplus\R$. The subspace
$\HH(B)$ is intrinsic to $X$.

Under the hypotheses of Theorem~\ref{thm:rank} or~\ref{thm:proper},
the non-Euclidean factors can be grouped to give
\begin{equation}\label{eq:coneprod}
 Z\iso\R^n\lp C_0(L_1)\lp \cdots\lp C_0(L_k)\lp N,
 \qquad N=\prod_{j\in J}^{\ell^2}(N_j,o_j).
\end{equation}
Among the irreducible non-Euclidean factors, the $C_0(L_i)$ have unique
vertices $v_i$ and the $N_j$ have no vertex. An empty product is a point.
The number $k$ is finite. The set $J$ is finite in the finite-rank
case and at most countable in the proper case. Then
\begin{align}
 N\ne\{\mathrm{pt}\}\quad &\Longrightarrow\quad
    \Pgeo(X)=\{\omega\},\label{eq:onepole}\\
 N=\{\mathrm{pt}\}\quad &\Longrightarrow\quad
    \Pgeo(X)=\{\omega\}\cup
    \bigl(\R^n\times\{v_1\}\times\cdots\times\{v_k\}\bigr)
    \ \cong_{\rm top}\ S^n.\label{eq:sphere}
\end{align}
In this setting, isometries taking one admissible pole to another
and fixing a prescribed interior point transport the factor fibers
of the normalized boundaries
and their hyperbolic lifts, up to permutation of the non-Euclidean
factors.
\end{theorem}
\begin{proof}
\emph{The distinguished subspace.}
Equation~\eqref{eq:poles} settles the case of an empty vertex set.
Otherwise Lemma~\ref{lem:twovertices} identifies $B$ with a fiber
of the Hilbert factor, hence with a closed convex subset of $Z$.
By Lemma~\ref{lem:H-distance} the inclusion $Y=\HH(B)\subset X$ is
isometric. Its image is closed by completeness and convex by uniqueness
of segments in $X$. Lemma~\ref{lem:H-boundary} gives
\[
 \bd Y=\{\omega\}\cup B=\Pgeo(X).
\]
Every point of $Y$ lies on a vertical line with both ends in $\bd Y$.
Conversely, two distinct ends of $Y$ are joined by a line in $Y$,
and this line is unique even in $X$. Hence $Y$ is precisely the
union of the lines whose two ends are admissible. This description
is independent of the initial pole and invariant under all isometries
of $X$.

\emph{The visual topology.}
Fix $p\in Y$. The rays from $p$ in $Y$ carry the subspace
topology of uniform convergence on bounded intervals in $X$.
Identify $B$ with $E$. In upper half-space coordinates on $Y$ the
map $(y,x)\mapsto(y/y_p,(x-x_p)/y_p)$ is an isometry by \eqref{eq:H-cosh},
so we may take $p=(1,0)$. Its unit directions are $S(E\oplus\R)$. Indeed every nonvertical ray lies over a line
through the origin by the strip description in Lemma~\ref{lem:H-boundary}, and each
such vertical plane is hyperbolic. Conversely, every unit direction with a nonzero horizontal component
determines a ray in the corresponding plane. The two remaining
directions give the vertical rays.

Any two rays $\gamma_u,\gamma_v$ with initial directions $u,v$
lie in the hyperbolic subspace over the span of their horizontal
components, of hyperbolic dimension at most three. The hyperbolic
cosine law in this subspace gives
\[
 \cosh d(\gamma_u(t),\gamma_v(t))
 =\cosh^2t-\sinh^2t\,\langle u,v\rangle
 =1+\tfrac12\sinh^2t\,\|u-v\|^2.
\]
Equivalently,
\[
 \sinh\!\left(\tfrac12d(\gamma_u(t),\gamma_v(t))\right)
     =\tfrac12\sinh(t)\,\|u-v\|.
\]
This includes the vertical line case. The right-hand side is
nondecreasing in $t$, so convergence at any fixed positive time
is equivalent both to norm convergence of the directions and to
uniform convergence on bounded time intervals. Dividing by $\sinh t$
and passing to the limit gives
$\rho_p(\gamma_u(\infty),\gamma_v(\infty))=\|u-v\|/2$
by the definition of the Gromov product.

\emph{The decomposition.}
We now impose one of the two decomposition hypotheses, allowing
again for the possibility that $\Tip(Z)$ is empty.
In the decomposition of Theorem~\ref{thm:rank} or~\ref{thm:proper},
separate the irreducible non-Euclidean factors according to whether
they admit a cone vertex. Grouping the vertex-free factors into $N$
gives \eqref{eq:coneprod}. In the countable case the same basepoints
can be retained, since regrouping nonnegative squared distances
preserves both the product domain and the metric. The finite-rank
case gives only finitely many factors. In the proper case the
observation after Lemma~\ref{lem:tips} gives finiteness of $k$.
Each $C_0(L_i)$ has a unique vertex $v_i$ by Lemma~\ref{lem:twovertices},
since a line factor would contradict irreducibility or make the
factor itself a line.

If $N$ is nontrivial, a vertex of $Z$ would project to a vertex
of each $N_j$ by \eqref{eq:prodtips}, which is impossible. This
proves \eqref{eq:onepole}. If $N$ is a point, every point of
$\R^n$ is a cone vertex, so \eqref{eq:prodtips} gives
\[
 B=\R^n\times\{v_1\}\times\cdots\times\{v_k\}.
\]
Now $Y\iso\Hyp^{n+1}$, and the visual calculation above identifies
$\bd Y$ with $S^n$. This proves \eqref{eq:sphere}.

\emph{Transport of fibers.}
Fix $o\in X$ and distinct admissible poles $\eta,\eta'$.
By Theorem~\ref{thm:rigid} we can choose $A$ fixing $o$ with
$A\eta=\omega$, using the identity if $\eta=\omega$. The pole
$A\eta'$ is again admissible and differs from $\omega$. The same
theorem gives an involution $J$ fixing $o$ and interchanging
$\omega$ and $A\eta'$. Then $A^{-1}JA$ interchanges $\eta,\eta'$
and fixes $o$.

For any isometry $F$ with $Fo=o$ and $F\eta=\eta'$ we have
$b_{\eta',o}\circ F=b_{\eta,o}$ and
$\partial F:(Z_\eta,r_{\eta,o})\to(Z_{\eta'},r_{\eta',o})$ is an
isometry, where $Z_\eta=\bd X\setminus\{\eta\}$. Thus the fiber
through $z\in Z_\eta$ of each canonical factor goes to the corresponding
fiber through $\partial F(z)$, with the same permutation for all $z$
by Section~\ref{sec:derham}. Writing $\ell_z^\eta$ for the pole
line parametrized by $b_{\eta,o}$, we have
\[
 F\ell_z^\eta(t)=\ell_{\partial F(z)}^{\eta'}(t).
\]
Taking the union over a fiber proves the statement for its lift.
\end{proof}

\paragraph{Normalization away from the distinguished subspace.}
Suppose $B=\Tip(Z)\ne\varnothing$. Write $Z=E\lp W$ as in
Lemma~\ref{lem:twovertices}, with $B=E\times\{w_*\}$. For $o=(y,u,w)\in X$ in upper half-space
coordinates, put $R^2=y^2+d_W(w,w_*)^2$. By \eqref{eq:H-cosh},
\[
 \cosh d(o,(s,v,w_*))=\frac{s^2+R^2+\|v-u\|^2}{2sy}\ge R/y,
\]
with equality exactly at $p=(R,u,w_*)$, the nearest point in $Y$.
For $x\in B$ identify $x$ with its $E$-coordinate and put
$Q_x=R^2+\|x-u\|^2$. Normalize the two Busemann functions at $x$
and $\omega$ to vanish at the point of height zero on the vertical
over $x$. At that point the Gromov product of the two ends vanishes.
By the basepoint formula and Section~\ref{sec:markings},
\[
 2(x|\omega)_o=\log(Q_x/y)-\log y,\qquad
 \rho_o(x,\omega)=\frac{y}{\sqrt{Q_x}}.
\]
Using $r_{\omega,o}(x,x')=\|x-x'\|/y$ in \eqref{eq:Hamenstadt}
then gives
\[
 \rho_o(x,x')=\frac{y\|x-x'\|}{\sqrt{Q_xQ_{x'}}}.
\]
At $p$ the quantities $Q_x$ are unchanged and the numerator in
each Bourdon distance acquires the factor $R/y$. Thus
$\rho_o|_{\bd Y}=(y/R)\rho_p|_{\bd Y}$. Since $\rho_p$ has diameter
one on $\bd Y$, we obtain
\[
 \diam_{\rho_o}\Pgeo(X)=\frac{1}{\cosh d(o,Y)}.
\]
The visual topology is unchanged.

\subsection{Cone and join factors}\label{sec:conical}
Each link $L_i$ in \eqref{eq:coneprod} is join-irreducible.
Indeed, a join with two nonempty factors would give a nontrivial
product splitting of $C_0(L_i)$ by \eqref{eq:conejoin}. If $L_i$ were a round
sphere, $C_0(L_i)$ would be a Euclidean space, also excluded. Put
\[
 \Sigma=S^{n-1}*L_1*\cdots*L_k ,
\]
omitting the round factor for $n=0$ and taking $\Sigma=\varnothing$
if $n=k=0$. This is the link of the conical block at the vertex
$(0,v_1,\ldots,v_k)$. Under the finite-rank hypothesis the block
has finite affine rank as a factor of $Z$. In the proper case its
unit sphere is compact and so is the link, since the chordal and
angular metrics induce the same topology. This also applies to each
$L_i$. Thus Theorem~\ref{thm:spherical} or Corollary~\ref{cor:compact}
gives the canonical join decomposition at the specified vertex.
By \eqref{eq:conejoin} and Theorem~\ref{thm:recognition} we have
\begin{align}
 C_0(\Sigma)&\iso\R^n\lp C_0(L_1)\lp \cdots\lp C_0(L_k),\label{eq:joinblock}\\
 Z&\iso C_0(\Sigma)\lp N,\label{eq:joinbase}\\
 X&\iso\HH(C_0(\Sigma))\bx\HH(N)\label{eq:joinlift}\\
  &\iso\Hyp^{n+1}\bx\HH(C_0(L_1))\bx\cdots\bx\HH(C_0(L_k))\bx\HH(N).\notag
\end{align}
The last line is a finite marked Busemann product, even for infinite
$J$. In that case $\HH(N)$ denotes the single completed product
of Definition~\ref{def:completed}. A marked line may be omitted.

In both decomposition regimes $E$ identifies with the Euclidean
block $\R^n$. Indeed, a Hilbert factor has finite dimension by finite
rank or properness. The grouping statements in Section~\ref{sec:derham}
place every line factor in the Euclidean block. Conversely, all translations
of that block extend to Clifford translations of $Z$.

When $n>0$, the round factor $S^{n-1}$ in $\Sigma$, the Euclidean
block $\R^n$ and the real-hyperbolic block $\Hyp^{n+1}$ determine
one another. If $N$ is a point, the admissible poles form the visual
sphere $S^n$. For $n>0$ its dimension exceeds that of the round link
factor by one. For $n=0$ we obtain $S^0$, including the case in which
$Z$ is a point and $X$ a line.

More generally, write $Z=\R^n\lp W$. For any $w\in W$ the slice
$\HH(\R^n\times\{w\})$ contains $\omega$ in its ideal boundary.
Equations~\eqref{eq:poles} and~\eqref{eq:prodtips} give
\[
 \Pgeo(X)=\{\omega\}\cup\bigl(\R^n\times\Tip(W)\bigr).
\]
Thus all the finite ideal endpoints of this slice are admissible
if $w\in\Tip(W)$, and none are admissible otherwise. In
\eqref{eq:sphere} precisely the slice through the tuple of vertices
has this property. This explains the distinction between the slices
$v=\mathrm{constant}$ in Example~\ref{ex:half}.

Even for an admissible change of pole, the coordinates in the original
factorization may change. For example, $J_\lambda$ in
\eqref{eq:J} multiplies the cone radii by a common factor depending
on the interior point. The conclusion of Theorem~\ref{thm:locus}
concerns the resulting transport of the factor fibers between the
two normalized boundaries and of their lifts in $X$.

\paragraph{Scope and further questions.}
The exact boundary metric determines the marked factors in
Theorem~\ref{thm:main}. Theorem~\ref{thm:treecounter} shows what
can happen when the exact metric is ultrametric, and
Example~\ref{ex:half} shows why passage to a bilipschitz equivalent
length metric can change the set of admissible poles.
It remains to determine which features of a marked decomposition
can be recovered from a general exact boundary that fails to be a
length space. Another question is how to compare factorizations
with unrelated choices of the factor poles.

\Needspace{10\baselineskip}
\pdfbookmark[1]{Acknowledgments}{ack}

\section*{Acknowledgments}
This paper arose in close collaboration with ChatGPT, an AI assistant
developed by OpenAI. While the collaboration involved exploring proof
strategies, refining arguments, locating references as well as drafting
and revising the manuscript, the author takes full responsibility for
the mathematical content and the final text.

\Needspace{9\baselineskip}
\pdfbookmark[1]{References}{biblio}

\medskip
\noindent\textsc{Thomas Foertsch}\par
\noindent Kantonsschule Im Lee, Rychenbergstrasse 140, 8400 Winterthur, Switzerland.

\end{document}